\documentclass[11pt]{amsart}
\usepackage{amssymb}
\usepackage[margin=1.15in]{geometry}
\usepackage{enumitem}
\newtheorem{theorem}{Theorem}[section]
\newtheorem{proposition}[theorem]{Proposition}
\newtheorem{lemma}[theorem]{Lemma}
\newtheorem{corollary}[theorem]{Corollary}
\newtheorem*{thmA}{Theorem A}
\newtheorem*{thmB}{Theorem B}
\newtheorem*{thmC}{Theorem C}
\newtheorem*{thmD}{Theorem D}
\theoremstyle{definition}
\newtheorem{definition}[theorem]{Definition}
\newtheorem{example}[theorem]{Example}
\theoremstyle{remark}
\newtheorem{remark}[theorem]{Remark}
\newcommand{\N}{\mathbb N}
\newcommand{\M}{\mathcal M}
\newcommand{\D}{\mathcal D}
\DeclareMathOperator{\tr}{tr}
\numberwithin{equation}{section}
\title[Disjointness preserving operators in operator ideals]{Compact disjointness preserving operators in operator ideals: nuclearity, spectrum and trace}
\author{H. Duru}
\address{Department of Mathematics, Faculty of Science, Istanbul University, Istanbul, Turkiye}
\email{hduru@istanbul.edu.tr}  
\author{A. Kitover}
\address{Department of Mathematics, Community College of Philadelphia, Philadelphia 19130, PA, USA}
\email{akitover@ccp.edu}
\author{M. Orhon}
\address{Department of Mathematics and Statistics, University of New Hampshire, Durham, NH 03824, USA}
\email{mo@unh.edu}

\begin{document}
\begin{abstract}
Every compact disjointness preserving operator $T$ between Banach lattices $X$ and $Y$ has the form $T=\sum_j\lambda_j\,\delta_j\otimes u_j$, where the $\delta_j$ are distinct atoms of $X^*$ and the $u_j$ are disjoint normalized elements of $Y$. For every maximal, right-accessible Banach operator ideal $\mathfrak A$ we characterize membership of $T$ in $\mathfrak A$ by a K\"othe-dual condition on $(\lambda_j)$. Order continuity of $(\lambda_j)$ in the K\"othe dual is sufficient for membership in the minimal kernel $\mathfrak A^{\min}$; it is also necessary if $\mathfrak A$ is injective, and for nuclear operators whenever, e.g., the target space has the approximation property. The condition is formulated in a sequence lattice $E$ built from the coordinate functionals of the $\delta_j$ in $X^{**}$, so no order continuity is assumed. This covers integral, nuclear, $r$-integral, $r$-nuclear and $p$-summing operators. For AM-spaces, in particular $C(K)$, nuclearity is equivalent to $\sum_j\lambda_j<\infty$ for every target lattice. This gives explicit formulas for the nuclear, $p$-summing and $r$-nuclear norms of weighted composition operators $C(K)\to C(L)$. We characterize the Banach lattices $Y$ into which every compact integral disjointness preserving operator from $\ell_1$ (more generally, from an AL-space whose dual has infinitely many atoms) is nuclear, and we treat Orlicz and Lorentz targets. For $T:X\to X$ we describe the nonzero spectrum, with algebraic multiplicities, through the cycles of an index map, extending Kamowitz's theorem on $C(K)$. If $X$ has the approximation property, the trace of a nuclear $T$ equals the cycle-wise sum of its eigenvalues. The eigenvalues of a nuclear $T$ are absolutely summable under a permutation condition on $E$, but not in general. For $E\simeq\ell_{p_1}\oplus\dots\oplus\ell_{p_m}$, $p_1\le\dots\le p_m$, the eigenvalues of every integral (in particular every nuclear) $T$ lie in $\ell_c$, $1/c=1-\frac12(1/p_1-1/p_m)$, and this exponent is optimal.
\end{abstract}
\maketitle

\section{Introduction}
A linear operator $T:X\to Y$ between Banach lattices is \emph{disjointness preserving} if $|x_1|\wedge|x_2|=0$ implies $|Tx_1|\wedge|Tx_2|=0$. On spaces of continuous functions these are exactly the weighted composition operators $f\mapsto u\cdot(f\circ\varphi)$. Kamowitz \cite{Ka} characterized the compact ones on $C(K)$ and computed their spectra. Compact lattice homomorphisms between Banach lattices were described by Wickstead \cite[Theorem~5.3]{W1}: they are exactly the norm convergent sums $\sum_k\varphi_k\otimes y_k$ with real lattice homomorphisms $\varphi_k$ (extremal elements of $X^*_+$) and pairwise disjoint $y_k\in Y_+$. The same result was obtained independently by de Pagter in an unpublished manuscript (see \cite[p.~252]{W1}). Arenson and the second author \cite{AK} extended it to arbitrary compact disjointness preserving operators:
\begin{equation}\label{e:AK}
T=\sum_{j\in J}\lambda_j\,\delta_j\otimes u_j ,
\end{equation}
where $J$ is finite or countable, the $\delta_j$ are pairwise distinct atoms of $X^*$ of norm one (real lattice homomorphisms), the $u_j\in Y$ are pairwise disjoint with $\|u_j\|=1$, $\lambda_j>0$, and the series is summable in operator norm. The data are unique up to renaming.

The purpose of this paper is to describe when such an operator belongs to a given operator ideal: nuclear, integral, $r$-nuclear, $p$-summing, and so on. We also determine its eigenvalue distribution and trace. Special cases appear in the literature. Tong \cite{Tong}, Crone, Fleming and Jessup \cite{CFJ}, and Garling \cite{Ga} treated diagonal operators between sequence spaces. Recently Al~Ghafri, Estaremi and Shamsigamchi \cite{AES} treated nuclear weighted composition operators $L^p\to L^q$ (see Remark~\ref{r:AES}).

\subsection*{The reduction}
Since $X^*$ is Dedekind complete, each atom $\delta_j$ spans a projection band, and the band projection has the form $\varphi\mapsto c_j(\varphi)\delta_j$ with $c_j\in X^{**}$. The coordinate functionals $c_j$ are disjoint and normalized. They span in $X^{**}$ an order continuous sequence lattice $E$. When $X$ is order continuous, $c_j$ is the atom of $X$ dual to $\delta_j$; for $X=C(K)$, $E=c_0$. Let $F$ be the sequence lattice spanned by the $u_j$ in $Y$. For an operator ideal $\mathfrak B$, let $\D_{\mathfrak B}=\D_{\mathfrak B}(Y;F,E)$ be the space of diagonal maps $D_\mu:F\to E$ that extend to operators $S\in\mathfrak B(Y,E)$, $Su_j=\mu_je_j$, normed by the least $\mathfrak B$-norm of such an extension (Definition~\ref{d:D}). Let $\D^\times_{\mathfrak B}$ be its K\"othe dual and $(\D^\times_{\mathfrak B})_a$ the order continuous part.

\begin{thmA}[Theorem~\ref{t:gen}]
Let $X,Y$ be Banach lattices, $T$ as in \eqref{e:AK}, and $\mathfrak A$ a maximal, right-accessible Banach operator ideal. Then $T\in\mathfrak A$ iff $\lambda\in\D^\times_{\mathfrak A^*}$, and $\|T\|_{\mathfrak A}=\|\lambda\|_{\D^\times_{\mathfrak A^*}}$. If $\lambda\in(\D^\times_{\mathfrak A^*})_a$, then $T\in\mathfrak A^{\min}$ with the same norm. The converse holds for injective $\mathfrak A$. For nuclear operators it holds whenever $Y$ is order continuous, or $Y$ or $E^*$ has the approximation property (the latter holds, e.g., if $E^\times$ is order continuous or $E\simeq\ell_1$), and also under an approximation property condition on ultraproducts of the finite sections of $E$. In these cases $T$ is nuclear iff $\lambda\in(\D^\times)_a$, and $\nu(T)=i(T)=\|\lambda\|_{\D^\times}$. Moreover $\pi_p(T)=\pi_p(D_\lambda:E\to F)$.
\end{thmA}

The space $\D$ depends on how the $u_j$ sit in $Y$, not only on $F$ (Example~\ref{e:gap}). If the finite disjoint spans $\operatorname{span}\{u_j:j\in A\}$ are uniformly complemented, with constant $\kappa$, then $\D$ may be replaced by the multiplier space $\M(F,E)$ up to the factor $\kappa$. In general $\kappa$ can be infinite, already for disjoint sequences in reflexive Orlicz and Lorentz spaces (Remark~\ref{r:kappalit}).

\subsection*{Computations}
In several situations $\D$ can be computed explicitly.

\begin{thmB}[Corollaries~\ref{c:AM}, \ref{c:wco}]
If $X$ is an AM-space, then for every Banach lattice $Y$ a compact disjointness preserving $T:X\to Y$ is nuclear iff it is integral iff $\sum_j\lambda_j<\infty$, and $\nu(T)=i(T)=\sum_j\lambda_j$. For a compact weighted composition operator $uC_\varphi:C(K)\to C(L)$ put $\lambda_j=\sup\{|u(x)|:\varphi(x)=k_j\}$, where $\{k_j\}=\varphi(\operatorname{coz}u)$. Then
\[
\nu=i=\pi_1=\|\lambda\|_1,\qquad\pi_p=\|\lambda\|_p,\qquad\nu_r=i_r=\|\lambda\|_r .
\]
\end{thmB}

When $E=\ell_1$ (for instance $X=\ell_1$), $\D^\times$ is computed for every $Y$. Then nuclearity amounts to norm convergence of $\sum_j\lambda_ju_j$, and integrality to boundedness of its partial sums.

\begin{thmC}[Theorems~\ref{t:dust}, \ref{t:ri}]
Every compact integral disjointness preserving operator from $\ell_1$ (or from any AL-space whose dual has infinitely many atoms) into $Y$ is nuclear iff $Y$ contains no finely divisible  $c_0$-sequence. For rearrangement invariant Banach function spaces with the Fatou property and $\varphi_Y(0+)=0$ this holds iff $Y$ is order continuous. This decides the question for Orlicz and Lorentz spaces.
\end{thmC}

\subsection*{Spectrum and trace}
For $T:X\to X$, every $\delta_i$ is nonzero on at most one $u_j$, which defines a partial map $\theta$ of $J$ into itself, with weights $w_i=\lambda_i\delta_i(u_{\theta(i)})$.

\begin{thmD}[Theorems~\ref{t:spec}, \ref{t:trace}, \ref{t:pq}]
Let $T$ be a compact disjointness preserving operator on a Banach lattice $X$.
\begin{enumerate}[label=(\alph*)]
\item The nonzero eigenvalues of $T$, with algebraic multiplicities, are the roots of $\mu^{|C|}=\prod_{i\in C}w_i$ over the cycles $C$ of $\theta$.
\item If $T$ is nuclear and $X$ has the approximation property, then $\tr T$ is the sum of the eigenvalues taken cycle by cycle. If the cycle permutations are uniformly bounded on $E$, the eigenvalues are absolutely summable, with $\sum|\mu_k|\le\rho(T)\,\nu(T)$.
\item If $T$ is integral (in particular, if $T$ is nuclear) and $E\simeq\ell_{p_1}\oplus\dots\oplus\ell_{p_m}$, $p_1\le\dots\le p_m$, the eigenvalues lie in $\ell_c$, $1/c=1-\frac12(1/p_1-1/p_m)$. This is sharp; for $p_1=1$, $p_m=\infty$ it is Grothendieck's $\ell_2$, attained by the Kaiser--Retherford example. For $m=2$ and cyclic diagonal operators this is due to Kaiser and Retherford \cite[Theorem~3]{KR}.
\end{enumerate}
\end{thmD}

Part (c) shows that, for disjointness preserving operators, the eigenvalue type of the nuclear operators is determined by the geometry of $E$ and interpolates exactly between $\ell_1$ and Grothendieck's $\ell_2$. For lattices $E$ between $\ell_p$ and $\ell_q$, such as infinite mixed-norm sums, we obtain a weaker exponent (Proposition~\ref{p:crude}); whether the exponent of (c) holds there is open (Section~\ref{s:open}). Part (a) contains Kamowitz's description of the spectrum of compact weighted composition operators on $C(K)$ \cite[Theorem~A(2)]{Ka}, and adds the multiplicities. Part (b) should be compared with the general theory. For nuclear operators on Banach spaces the eigenvalues are only square summable, and the trace formula is known in general on the ideal $\mathfrak N_{1,2}$ \cite[3.8.1, 4.7.15]{PE}.

The paper is organized as follows. Section~\ref{s:prel} recalls the necessary notions on Banach lattices and operator ideals. Section~\ref{s:seq} treats operators $W:E\to Y$ from an order continuous sequence lattice, $We_j=\lambda_ju_j$. Section~\ref{s:gen} reduces the general case to this one. Section~\ref{s:kappa} compares $\D$ with $\M(F,E)$. Sections~\ref{s:CK}--\ref{s:LpLq} contain the computations. Section~\ref{s:spec} is devoted to spectrum and trace. Section~\ref{s:open} lists open problems.

Disjointness preserving operators are also defined on Banach $C(K)$-modules, and compact ones on finitely generated modules admit a series representation by finite-rank blocks \cite{KO}. Several results of this paper, in particular the formula for the nuclear norm when the domain is of AM-type and the description of the nonzero spectrum with algebraic multiplicities, extend to finitely generated Banach $C(K)$-modules. We plan to treat these extensions in a sequel.

All Banach lattices are real. In Section~\ref{s:spec} the spectrum, eigenvalues, algebraic multiplicities and trace of $T:X\to X$ are those of its complexification $T_{\mathbb C}$ on $X_{\mathbb C}=X\oplus iX$; a nuclear representation of $T$ is also one of $T_{\mathbb C}$, so $\tr T_{\mathbb C}=\tr T$. $\nu$, $i$, $\pi_p$, $\nu_r$, $i_r$ denote the nuclear, integral, $p$-summing, $r$-nuclear and $r$-integral norms.

\section{Preliminaries}\label{s:prel}
For the reader's convenience we recall the notions used below. For Banach
lattices we refer to \cite{MN}, \cite{LT2}; for operator ideals to
\cite{P}, \cite{DF}, \cite{DJT}. $L(X,Y)$ denotes the bounded operators,
$X^*$ the dual, and $k_X:X\to X^{**}$ the canonical embedding. $\operatorname{FIN}(X)$
is the set of finite-dimensional subspaces of $X$ and $\operatorname{COFIN}(Y)$
the set of closed finite-codimensional subspaces of $Y$; for $M\in\operatorname{FIN}(X)$
and $L\in\operatorname{COFIN}(Y)$, $I_M:M\to X$ is the inclusion and
$Q_L:Y\to Y/L$ the quotient map.

\subsection*{Banach lattices}
Elements $x,y$ of a Banach lattice are \emph{disjoint} if $|x|\wedge|y|=0$.
A \emph{band} is an order closed ideal; it is a \emph{projection band} if it
is complemented by its disjoint complement, and then the corresponding
\emph{band projection} is a positive projection of norm at most one.
In a \emph{Dedekind complete} lattice, in which every order bounded set has a
supremum, every band is a projection band; dual lattices $X^*$, in
particular $X^{**}$, are Dedekind complete. An \emph{atom} is a positive
element $a\ne0$ such that $0\le x\le a$ implies $x\in\mathbb R a$. The atoms of
$X^*$ of norm one are exactly the real lattice homomorphisms $X\to\mathbb R$
of norm one. A Banach lattice is \emph{order continuous} if every
downward directed net with infimum $0$ converges to $0$ in norm, and
\emph{KB} if every increasing norm bounded sequence of positive elements
converges in norm. An \emph{AM-space} is a Banach lattice with
$\|x\vee y\|=\max\{\|x\|,\|y\|\}$ for $x,y\ge0$ (e.g.\ $C(K)$, $c_0$), and an
\emph{AL-space} one with $\|x+y\|=\|x\|+\|y\|$ for $x,y\ge0$ (e.g.\
$L^1(\mu)$, $\ell_1$). An operator $T:X\to Y$ is \emph{disjointness
preserving} if it maps disjoint elements to disjoint elements; a
\emph{lattice homomorphism} if $|Tx|=T|x|$.

A \emph{Banach sequence lattice} on a countable set $J$ is a Banach lattice of
real functions on $J$ with the pointwise order, containing the finitely
supported functions, in which $|s|\le|t|$ implies $\|s\|\le\|t\|$. For such a
lattice $E$ the \emph{K\"othe dual} is
$E^\times=\{\lambda:\sum_j|\lambda_jt_j|<\infty\ \text{for all }t\in E\}$,
normed by $\|\lambda\|_{E^\times}=\sup\{\sum_j|\lambda_jt_j|:\|t\|_E\le1\}$, and
its \emph{order continuous part} $(E^\times)_a$ consists of those $\lambda$
with $\|\lambda\chi_{J\setminus A}\|_{E^\times}\to0$ as the finite set $A$
increases. For two sequence lattices $F,E$ on $J$, $\M(F,E)$ is the space of
\emph{multipliers} $\mu$, for which the diagonal map $D_\mu t=(\mu_jt_j)$ is
bounded from $F$ to $E$. The spaces $\M_{\mathfrak B}$, $\D_{\mathfrak B}$ and
their K\"othe duals used in this paper are defined in Section~\ref{s:seq}.

\subsection*{Operator ideals}
A \emph{Banach operator ideal} $(\mathfrak A,\|\cdot\|_{\mathfrak A})$
\cite{P}, \cite{DF} assigns to every pair of Banach spaces $X,Y$ a linear subspace
$\mathfrak A(X,Y)\subseteq L(X,Y)$ with a complete norm $\|\cdot\|_{\mathfrak
A}$ such that
\begin{enumerate}[label=(\roman*)]
\item every finite rank operator belongs to $\mathfrak A$, and
$\|x^*\otimes y\|_{\mathfrak A}=\|x^*\|\,\|y\|$;
\item $\|S\|\le\|S\|_{\mathfrak A}$;
\item if $R\in L(Y,Y_0)$, $S\in\mathfrak A(X,Y)$ and $T\in L(X_0,X)$, then
$RST\in\mathfrak A(X_0,Y_0)$ and $\|RST\|_{\mathfrak A}\le\|R\|\,
\|S\|_{\mathfrak A}\,\|T\|$.
\end{enumerate}
Here $x^*\otimes y$ is the operator $x\mapsto x^*(x)y$. On finite rank
operators the \emph{trace} is the linear functional with
$\tr(x^*\otimes x)=x^*(x)$.

\emph{The ideals used in this paper.} $L$ is the ideal of all bounded
operators with the operator norm; $\mathfrak F$ denotes the finite rank
operators, $\overline{\mathfrak F}$ the \emph{approximable} operators (norm
limits of finite rank operators) and $\mathfrak K$ the compact operators,
all with the operator norm.
\begin{itemize}
\item \emph{Nuclear operators} $\mathfrak N$: $S\in\mathfrak N(X,Y)$ if
$S=\sum_kx_k^*\otimes y_k$ with $\sum_k\|x_k^*\|\,\|y_k\|<\infty$, and
$\nu(S)$ is the infimum of this sum over all such representations.
\item \emph{$r$-nuclear operators} $\mathfrak N_r$, $1\le r<\infty$: $S=
\sum_k\sigma_kx_k^*\otimes y_k$ with $\sigma\in\ell_r$, $\|x_k^*\|\le1$, and
$(y_k)$ weakly $r'$-summable, i.e.\
$w_{r'}(y_k)=\sup_{\|y^*\|\le1}\|(y^*(y_k))_k\|_{r'}<\infty$;
$\nu_r(S)=\inf\|\sigma\|_r\,w_{r'}(y_k)$. Here $1/r+1/r'=1$, and $r=1$ gives
$\mathfrak N$.
\item \emph{$p$-summing operators} $\Pi_p$, $1\le p<\infty$: $S\in\Pi_p(X,Y)$
if there is $C$ with $\bigl(\sum_k\|Sx_k\|^p\bigr)^{1/p}\le
C\sup_{\|x^*\|\le1}\bigl(\sum_k|x^*(x_k)|^p\bigr)^{1/p}$ for all finite
families $(x_k)$; $\pi_p(S)$ is the least such $C$. By Pietsch's
domination theorem, $S$ is $p$-summing iff $\|Sx\|\le C\bigl(\int_{B_{X^*}}|x^*(x)|^p
\,d\mu(x^*)\bigr)^{1/p}$ for a regular probability measure $\mu$ on the weak$^*$
compact unit ball $B_{X^*}$, and $\pi_p(S)$ is the least such $C$
\cite[Chapter~2]{DJT}.
\item \emph{$r$-integral operators} $\mathfrak I_r$, $1\le r<\infty$:
$S\in\mathfrak I_r(X,Y)$ if there are a probability space $(\Omega,\mu)$ and
operators $A\in L(X,L^\infty(\mu))$, $B\in L(L^r(\mu),Y^{**})$ with
$k_YS=BJ_rA$, where $J_r:L^\infty(\mu)\to L^r(\mu)$ is the inclusion;
$i_r(S)=\inf\|A\|\,\|B\|$. For $r=1$ these are the (Grothendieck)
\emph{integral operators} $\mathfrak I$, with norm $i=i_1$; for $r=\infty$
one obtains the $\infty$-factorable operators $\mathfrak L_\infty$
(factorization of $k_YS$ through some $L^\infty(\mu)$), and we put
$\mathfrak I_\infty:=\mathfrak L_\infty$.
\end{itemize}
We have $\mathfrak N\subseteq\mathfrak I\subseteq\Pi_1$, with $\pi_1\le i\le
\nu$; more generally $\mathfrak N_r\subseteq\mathfrak I_r$ and $\Pi_p
\subseteq\Pi_q$ for $p\le q$.

\emph{Adjoint ideal.} For a Banach ideal $\mathfrak A$, the \emph{adjoint
ideal} $\mathfrak A^*$ \cite[9.1]{P}, \cite[Section~17]{DF} consists of those
$S\in L(X,Y)$ for which
\[
\|S\|_{\mathfrak A^*}=\sup\bigl\{|\tr(Q_LSI_MR)|:\ M\in\operatorname{FIN}(X),\
L\in\operatorname{COFIN}(Y),\ R\in L(Y/L,M),\ \|R\|_{\mathfrak A}\le1\bigr\}
\]
is finite. Thus $\mathfrak A^*$ is defined by trace duality with $\mathfrak A$
on finite-dimensional spaces; on finite-dimensional $M,N$ we have
$\mathfrak A(M,N)'=\mathfrak A^*(N,M)$ isometrically under the pairing
$(U,S)\mapsto\tr(SU)$ \cite[17.9]{DF}.

\emph{Maximal ideals.} The \emph{maximal hull} $\mathfrak A^{\max}$ of
$\mathfrak A$ \cite[Section~17]{DF} consists of those $S\in L(X,Y)$
for which
\[
\|S\|_{\mathfrak A^{\max}}=\sup\bigl\{\|Q_LSI_M\|_{\mathfrak A}:\
M\in\operatorname{FIN}(X),\ L\in\operatorname{COFIN}(Y)\bigr\}<\infty,
\]
and $\mathfrak A$ is \emph{maximal} if $\mathfrak A=\mathfrak A^{\max}$
isometrically. In other words, membership in a maximal ideal and its norm
are determined by the finite-dimensional ``pieces'' $Q_LSI_M$ of an operator.
Adjoint ideals are maximal, and $\mathfrak A^{\max}=\mathfrak A^{**}$
\cite[Section~17]{DF}. The ideals $L$, $\mathfrak I_r$ and $\Pi_p$ are maximal; $\mathfrak N$,
$\mathfrak N_r$, $\overline{\mathfrak F}$ and $\mathfrak K$ are not. For
instance $\mathfrak N^{\max}=\mathfrak I$.

\emph{Minimal kernel.} The \emph{minimal kernel} $\mathfrak A^{\min}$
\cite[8.6.1]{P}, \cite[22.1]{DF} is $\overline{\mathfrak F}\circ\mathfrak A
\circ\overline{\mathfrak F}$: $S\in\mathfrak A^{\min}(X,Y)$ if $S=ABC$ with
$A,C$ approximable and $B\in\mathfrak A$, normed by
$\|S\|_{\mathfrak A^{\min}}=\inf\|A\|\,\|B\|_{\mathfrak A}\,\|C\|$. On operators
between finite-dimensional spaces its norm coincides with that of
$\mathfrak A$ \cite[22.1]{DF}. For example $\mathfrak I^{\min}=\mathfrak N$,
$\mathfrak I_r^{\min}=\mathfrak N_r$ and $L^{\min}=\overline{\mathfrak F}$.

\emph{Injectivity and accessibility.} $\mathfrak A$ is \emph{injective}
\cite{P}, \cite{DF} if for every isometric embedding $J:Y\to Y_0$
and every $S\in L(X,Y)$ we have $S\in\mathfrak A$ iff $JS\in\mathfrak A$, and
then $\|JS\|_{\mathfrak A}=\|S\|_{\mathfrak A}$; the ideals $\Pi_p$ and $L$
are injective, while $\mathfrak I$ and $\mathfrak N$ are not. Accessibility
\cite[21.2]{DF} is a weak substitute for injectivity on finite-dimensional
domains. $\mathfrak A$ is \emph{right-accessible} if for every
finite-dimensional $G$, every Banach space $Y$, every $U\in L(G,Y)$ and
$\varepsilon>0$ there are $N\in\operatorname{FIN}(Y)$ with $U(G)\subseteq N$
and $U_0:G\to N$ with $U=I_NU_0$ and $\|U_0\|_{\mathfrak A}\le(1+\varepsilon)
\|U\|_{\mathfrak A}$. Note that $N$ may be larger than $U(G)$; requiring
$N=U(G)$ would be a much stronger condition. Dually, $\mathfrak A$ is
\emph{left-accessible} if every $U\in L(X,N)$ with $N$ finite dimensional
factors as $U=U_0Q_L$ with $L\in\operatorname{COFIN}(X)$ and
$\|U_0\|_{\mathfrak A}\le(1+\varepsilon)\|U\|_{\mathfrak A}$, and
\emph{accessible} if it is both. Every injective ideal is right-accessible.
Right-accessibility is what makes the norm of an operator on a
finite-dimensional space computable by trace duality against operators on
the whole space (fact~\ref{F1} below).

\subsection*{Facts used below}
We use the following facts.
\begin{enumerate}[label=(F\arabic*)]
\item\label{F1} Let $\mathfrak A$ be maximal, $G$ finite dimensional and
$U:G\to Y$. Then
\[
\|U\|_{\mathfrak A}\le\sup\bigl\{|\tr(SU)|:\ S\in L(Y,G),\ \|S\|_{\mathfrak
A^*}\le1\bigr\}.
\]
If $\mathfrak A$ is moreover right-accessible, then equality holds and
$\|U\|_{\mathfrak A^{\min}}=\|U\|_{\mathfrak A}$.
\item\label{F2} Adjoint ideals are maximal, and for a maximal $\mathfrak B$
we have $S^{**}\in\mathfrak B$ and $\|S^{**}\|_{\mathfrak B}=\|S\|_{\mathfrak
B}$ whenever $S\in\mathfrak B$ \cite[17.8, Corollaries~2 and~4]{DF}.
\item\label{F3} Let $\mathfrak A$ be maximal. If $S_n\to S$ in the strong
(even weak) operator topology and $\sup_n\|S_n\|_{\mathfrak A}<\infty$, then
$S\in\mathfrak A$ and $\|S\|_{\mathfrak A}\le\liminf_n\|S_n\|_{\mathfrak A}$
\cite[17.21]{DF}.
\item\label{F4} $\mathfrak A^{\min}=\overline{\mathfrak F}\circ\mathfrak
A\circ\overline{\mathfrak F}$, where $\overline{\mathfrak F}$ denotes the
approximable operators \cite[8.6.1]{P}, \cite[22.1]{DF}: every
$S\in\mathfrak A^{\min}$ factors as $S=ABC$ with $A,C$ approximable and
$\|A\|\,\|B\|_{\mathfrak A}\,\|C\|\le\|S\|_{\mathfrak A^{\min}}+\varepsilon$.
\end{enumerate}

\begin{proof}[Proof of \ref{F1}]
On finite-dimensional spaces $\mathfrak A(M,N)'=\mathfrak A^*(N,M)$
isometrically under the trace duality \cite[17.9]{DF}, \cite[9.1.2]{P}. By
maximality, $\|U\|_{\mathfrak A}=\sup_L\|Q_LU\|_{\mathfrak A}$ over
finite-codimensional $L\subseteq Y$, and $\|Q_LU\|_{\mathfrak A}=
\sup|\tr(RQ_LU)|$ over $R:Y/L\to G$ with $\|R\|_{\mathfrak A^*}\le1$; since
$\|RQ_L\|_{\mathfrak A^*}\le\|R\|_{\mathfrak A^*}$, the inequality follows.
If $\mathfrak A$ is right-accessible, write $U=I_NU_0$ as above. Then
$|\tr(SU)|=|\tr((SI_N)U_0)|\le\|SI_N\|_{\mathfrak A^*}\|U_0\|_{\mathfrak A}\le
(1+\varepsilon)\|S\|_{\mathfrak A^*}\|U\|_{\mathfrak A}$, and
$\|U\|_{\mathfrak A}\le\|U\|_{\mathfrak A^{\min}}\le\|U_0\|_{\mathfrak
A^{\min}}=\|U_0\|_{\mathfrak A}$ by \cite[22.1, Proposition~(1)]{DF}.
\end{proof}

Without right-accessibility the lower bound $\|U\|_{\mathfrak A}\ge|\tr(SU)|$
can only be obtained with $\|U_0\|_{\mathfrak A}$ in place of
$\|U\|_{\mathfrak A}$; this is why the hypothesis appears below.
The cases of interest are:
\begin{center}
\begin{tabular}{llll}
$\mathfrak A$ (maximal) & $\mathfrak A^*$ & $\mathfrak A^{\min}$ &
right-accessible\\ \hline
integral $\mathfrak I$ & $L$ & nuclear $\mathfrak N$ & yes\\
$r$-integral $\mathfrak I_r$ & $\Pi_{r'}$ & $r$-nuclear $\mathfrak N_r$ & yes\\
$p$-summing $\Pi_p$ & $\mathfrak I_{p'}$ & --- & yes (injective)
\end{tabular}
\end{center}
References: $L^*=\mathfrak I$, $\mathfrak I^*=L$ \cite[9.1.7]{P};
$\mathfrak I^{\min}=\mathfrak N$ \cite[22.2]{DF}; $\mathfrak I_r^*=\Pi_{r'}$,
hence $\Pi_p^*=\mathfrak I_{p'}$, with $\mathfrak I_\infty:=\mathfrak L_\infty$
the $\infty$-factorable operators \cite[17.12]{DF}; $\mathfrak
I_r^{\min}=\mathfrak N_r$ \cite[22.3, 33.6]{DF}. The tensor norms $\pi$ and
$g_r=\alpha_{r,1}$ associated with $\mathfrak I$ and $\mathfrak I_r$ are
accessible \cite[21.12]{DF}, hence so are $\mathfrak I$ and $\mathfrak I_r$
\cite[21.3]{DF}.

We also need an elementary lattice fact.

\begin{lemma}\label{l:disj}
Let $(y_n)$ be a norm convergent sequence of pairwise disjoint elements of a
Banach lattice. Then $y_n\to0$.
\end{lemma}

\begin{proof}
For $n\ne m$, $|y_n|=|y_n|-|y_n|\wedge|y_m|=(|y_n|-|y_m|)^+\le|y_n-y_m|$, so
$\|y_n\|\le\|y_n-y_m\|$, which is small for large $n,m$.
\end{proof}

\section{Operators from a sequence lattice}\label{s:seq}
Let $E$ be a Banach sequence lattice on a countable index set $J$ (identified with $\N$ when infinite) in which the unit vectors $e_j$ form a $1$-unconditional normalized basis. Then $E$ is order continuous, and its atoms are the multiples of $e_j$. For finite $A\subseteq J$ let $E_A=\operatorname{span}\{e_j:j\in A\}$, and let $P_A$ be the basis projection, of norm one. Let $Y$ be a Banach lattice, $(u_j)\subseteq Y$ pairwise disjoint with $\|u_j\|=1$, and $\lambda_j>0$. Let $F$ be the sequence lattice of $(u_j)$:
\[
\|t\|_F=\Bigl\|\sum_jt_ju_j\Bigr\|_Y\quad(t\text{ finitely supported}),
\]
completed. The operator $V:F\to Y$, $Ve_j=u_j$, is an isometry onto the closed span $[u_j]$; in general it is not a lattice homomorphism (it is one iff all $u_j\ge0$), but $|V t|=\sum_j|t_j|\,|u_j|$. Consider
\begin{equation}\label{e:W}
W:E\to Y,\qquad We_j=\lambda_ju_j ,
\end{equation}
assumed bounded and compact. On finitely supported vectors $W=VD_\lambda$, where $D_\lambda e_j=\lambda_je_j$. For finite $A$ let $W_A=W|_{E_A}$.

\begin{definition}\label{d:D}
Let $\mathfrak B$ be a Banach operator ideal. For finitely supported $\mu$ put
\[
\|\mu\|_{\M_{\mathfrak B}}=\|D_\mu:F\to E\|_{\mathfrak B},\qquad
\|\mu\|_{\D_{\mathfrak B}}=\inf\bigl\{\|S\|_{\mathfrak B}:\ S\in\mathfrak B(Y,E),\
Su_j=\mu_je_j\ \text{for all }j\bigr\}.
\]
For $\mathcal X\in\{\M_{\mathfrak B},\D_{\mathfrak B}\}$ put
\[
\|\lambda\|_{\mathcal X^\times}=\sup\Bigl\{\sum_j|\lambda_j\mu_j|:\ \mu\text{
finitely supported},\ \|\mu\|_{\mathcal X}\le1\Bigr\},
\]
and let $(\mathcal X^\times)_a$ consist of those $\lambda$ with $\|\lambda\chi_{J\setminus A}\|_{\mathcal X^\times}\to0$ as the finite set $A$ increases. Thus $\D_{\mathfrak B}$ consists of the diagonal maps $D_\mu:F\to E$ that extend to operators $S\in\mathfrak B(Y,E)$, $Su_j=\mu_je_j$, normed by the least $\mathfrak B$-norm of such an extension. For $\mathfrak B=L$ we write $\M=\M(F,E)$, the space of bounded diagonal multipliers $F\to E$, and $\D=\D(Y;F,E)$.
\end{definition}

Composing with $P_A$ shows that, for $\operatorname{supp}\mu\subseteq A$, we may take $S\in\mathfrak B(Y,E_A)$ in the definition of $\|\mu\|_{\D_{\mathfrak B}}$. Restricting an extension to $[u_j]$ gives $\|\mu\|_{\M_{\mathfrak B}}\le\|\mu\|_{\D_{\mathfrak B}}$.

\begin{lemma}[sign averaging]\label{l:avg}
Let $\mathfrak B$ be maximal, $A\subseteq J$ finite and $S\in\mathfrak
B(Y,E_A)$. There is $\bar S\in\mathfrak B(Y,E_A)$ with
$\|\bar S\|_{\mathfrak B}\le\|S\|_{\mathfrak B}$, $\bar Su_j=(Su_j)_j\,e_j$ for
$j\in A$ and $\bar Su_j=0$ for $j\notin A$. No order continuity of $Y$ is
needed.
\end{lemma}

\begin{proof}
$Y^{**}$ is Dedekind complete, so the bands $B_j$ of $Y^{**}$ generated by the
(images of the) $u_j$, $j\in A$, are pairwise disjoint projection bands. For
$\varepsilon\in\{\pm1\}^A$ let $M'_\varepsilon=\sum_{j\in A}\varepsilon_j
P_{B_j}+P_{\rm rest}$, an isometry of $Y^{**}$ with $|M'_\varepsilon z|=|z|$, and $M_\varepsilon$ the
sign isometry of $E_A$. Put $\bar S=\mathbb E_\varepsilon M_\varepsilon
S^{**}M'_\varepsilon k_Y$. By \ref{F2}, $\|\bar S\|_{\mathfrak B}\le
\|S\|_{\mathfrak B}$. For $j\in A$, $M'_\varepsilon u_j=\varepsilon_ju_j$, so
$(\bar Su_j)_i=\mathbb E_\varepsilon\varepsilon_i\varepsilon_j(Su_j)_i=
\delta_{ij}(Su_j)_j$. For $j\notin A$, $u_j$ is disjoint from every $B_i$,
$M'_\varepsilon u_j=u_j$, and $(\bar Su_j)_i=\mathbb E_\varepsilon\varepsilon_i
(Su_j)_i=0$.
\end{proof}

\begin{lemma}[finite sections]\label{l:fdA}
Let $\mathfrak A$ be maximal, $A$ finite, $W_A=W|_{E_A}:E_A\to Y$ and
$D_A=D_{\lambda\chi_A}:E_A\to F_A$. Then
\[
\|W_A\|_{\mathfrak A}\le\|\lambda\chi_A\|_{\D_{\mathfrak A^*}^\times},\qquad
\|D_A\|_{\mathfrak A}=\|\lambda\chi_A\|_{\M_{\mathfrak A^*}^\times},
\]
and the first inequality is an equality if $\mathfrak A$ is right-accessible.
\end{lemma}

\begin{proof}
By \ref{F1}, $\|W_A\|_{\mathfrak A}\le\sup|\tr(SW_A)|$ over
$S\in L(Y,E_A)$ with $\|S\|_{\mathfrak A^*}\le1$, with equality in the
right-accessible case, and
$\tr(SW_A)=\sum_{j\in A}\lambda_j(Su_j)_j$. By Lemma~\ref{l:avg} applied to
$\mathfrak B=\mathfrak A^*$ (maximal by \ref{F2}), $\mu_j=(Su_j)_j$ on $A$,
$\mu=0$ off $A$, satisfies $\|\mu\|_{\D_{\mathfrak A^*}}\le1$; hence
$\|W_A\|_{\mathfrak A}\le\|\lambda\chi_A\|_{\D^\times_{\mathfrak A^*}}$.
Conversely, if $Su_j=\mu_je_j$ for all $j$ and $\|S\|_{\mathfrak A^*}<1$, then
$M_\varepsilon P_AS$ is admissible and gives
$\tr=\sum_{j\in A}\varepsilon_j\lambda_j\mu_j$; choose the signs. The second
identity is proved in the same way, with $F_A$ in place of $Y$; since $F_A$ is
finite dimensional, only the trace duality on finite-dimensional spaces is
used. This part, and the sign averaging, are essentially Garling's
\cite[Theorems~5--8]{Ga}.
\end{proof}

\begin{theorem}\label{t:max}
Let $\mathfrak A$ be a maximal Banach operator ideal and $W$ as in \eqref{e:W}. If $\lambda\in\D^\times_{\mathfrak A^*}$, then $W\in\mathfrak A$ and $\|W\|_{\mathfrak A}\le\|\lambda\|_{\D^\times_{\mathfrak A^*}}$. If $\mathfrak A$ is moreover right-accessible, then $W\in\mathfrak A$ iff $\lambda\in\D^\times_{\mathfrak A^*}$, and $\|W\|_{\mathfrak A}=\|\lambda\|_{\D^\times_{\mathfrak A^*}}$.
\end{theorem}

\begin{proof}
Let $P_N$ be the basis projection onto the first $N$ coordinates. Then $WP_N=W_{[1,N]}P_N$, so $\|WP_N\|_{\mathfrak A}\le\|\lambda\|_{\D^\times}$ by Lemma~\ref{l:fdA}, and $WP_N\to W$ strongly because $(e_j)$ is a basis. Now apply \ref{F3}. In the right-accessible case, $\|\lambda\chi_A\|_{\D^\times}=\|W_A\|_{\mathfrak A}\le\|W\|_{\mathfrak A}$ for every finite $A$, by Lemma~\ref{l:fdA}.
\end{proof}

\begin{definition}\label{d:N}
We say that the pair $(E,Y)$ satisfies condition \textup{(N)} if one of the following holds:
\begin{enumerate}[label=\textup{(N\arabic*)}]
\item $Y$ is order continuous;
\item $Y$ has the approximation property;
\item $E^*$ $(=E^\times)$ has the approximation property;
\item for every free ultrafilter $\mathcal U$ on $\N$ and every sequence $A_1<A_2<\cdots$ of finite subsets of $J$, the ultraproduct $\prod_{\mathcal U}E_{A_n}$ has the approximation property;
\item $J=J_1\cup J_2$ disjointly, where $E_{J_1}$ satisfies \textup{(N4)} and $E_{J_2}^\times$ is order continuous.
\end{enumerate}
Here $A<B$ means $\max A<\min B$. Condition \textup{(N3)} holds if $E^\times$ is order continuous, since then the coordinate functionals $e_j^*$ form a basis of $E^*$. It also holds if $E$ is lattice isomorphic to $\ell_1(J)$ by an isomorphism mapping $e_j$ to $e_j$, since then $E^*\simeq\ell_\infty(J)$, a $C(K)$-space. In the latter case \textup{(N4)} holds as well: the ultraproducts in \textup{(N4)} are isomorphic to ultraproducts of the spaces $\ell_1^{A_n}$, which are abstract $L$-spaces, hence $L_1(\mu)$-spaces.
\end{definition}

\begin{theorem}\label{t:min}
Let $\mathfrak A$ be maximal and right-accessible, and $W$ as in \eqref{e:W}. Consider the conditions
\begin{enumerate}[label=(\alph*)]
\item $W\in\mathfrak A^{\min}$;
\item $W=KU$ for some Banach space $Z$, $U\in\mathfrak A(E,Z)$ and a compact $K:Z\to Y$;
\item $\lambda\in(\D^\times_{\mathfrak A^*})_a$.
\end{enumerate}
\begin{enumerate}[label=(\roman*)]
\item (c)$\Rightarrow$(a)$\Rightarrow$(b), and if (c) holds, then $\|W\|_{\mathfrak A^{\min}}=\|\lambda\|_{\D^\times_{\mathfrak A^*}}$.
\item If $\mathfrak A$ is injective, then (b)$\Rightarrow$(c).
\item Let $\mathfrak A=\mathfrak I$, so that $\mathfrak A^{\min}=\mathfrak N$ \cite[22.2]{DF}. If $(E,Y)$ satisfies \textup{(N)}, then (a)$\Rightarrow$(c). That is, $W$ is nuclear iff $\lambda\in(\D^\times)_a$, and then $\nu(W)=\|\lambda\|_{\D^\times}$.
\item Let $\mathfrak A=\mathfrak I_r$, so that $\mathfrak A^{\min}=\mathfrak N_r$. If $E^\times$ is order continuous, then (a)$\Rightarrow$(c).
\end{enumerate}
\end{theorem}

\begin{proof}
(i) (c)$\Rightarrow$(a). By \ref{F1} and Lemma~\ref{l:fdA},
$\|WP_M-WP_N\|_{\mathfrak A^{\min}}\le\|W_{(N,M]}\|_{\mathfrak A^{\min}}=
\|\lambda\chi_{(N,M]}\|_{\D^\times}\to0$. So $(WP_N)$ is Cauchy in $\mathfrak A^{\min}$; its limit is $W$, and $\|W\|_{\mathfrak A^{\min}}\le\|\lambda\|_{\D^\times}$. Conversely, $\|\lambda\chi_A\|_{\D^\times}=\|W_A\|_{\mathfrak A}\le\|W\|_{\mathfrak A}\le\|W\|_{\mathfrak A^{\min}}$ for every finite $A$, which gives the norm identity.

(a)$\Rightarrow$(b). By \ref{F4}, $W=ABC$ with $A$ approximable, hence compact, and $BC\in\mathfrak A$.

(ii) Let $W=KU$ with $U\in\mathfrak A(E,Z)$ and $K$ compact. For finite $A$ put $N_A=U(E_A)$, a finite-dimensional subspace of $Z$. If $z\in N_A$, $z=Ux$ with $x\in E_A$, then $Kz=Wx=\sum_{j\in A}x_j\lambda_ju_j$ lies in the band generated by $\{u_j:j\in A\}$.

\emph{Claim: for every $\varepsilon>0$ there is $N$ such that $\|Kz\|\le\varepsilon\|z\|$ for every finite $A\subseteq(N,\infty)$ and every $z\in N_A$.} Otherwise there are finite sets $A_1<A_2<\cdots$ and $z_n\in N_{A_n}$, $\|z_n\|=1$, with $\|Kz_n\|>\varepsilon$. The elements $Kz_n$ are pairwise disjoint, and since $K$ is compact a subsequence converges in norm. This contradicts Lemma~\ref{l:disj}.

Now let $A\subseteq(N,\infty)$ be finite, and let $U_A:E_A\to N_A$ be the corestriction of $U|_{E_A}$. Since $\mathfrak A$ is injective, $\|U_A\|_{\mathfrak A}=\|U|_{E_A}\|_{\mathfrak A}\le\|U\|_{\mathfrak A}$. Hence $W_A=(K|_{N_A})U_A$ and, by Lemma~\ref{l:fdA},
\[
\|\lambda\chi_A\|_{\D^\times}=\|W_A\|_{\mathfrak A}\le\|K|_{N_A}\|\,\|U_A\|_{\mathfrak A}\le\varepsilon\|U\|_{\mathfrak A}.
\]
Taking the supremum over $A$ gives $\|\lambda\chi_{(N,\infty)}\|_{\D^\times}\to0$.

(iii) Let $W=\sum_k\varphi_k\otimes y_k$ with $\varphi_k\in E^*$ and $\sum_k\|\varphi_k\|\|y_k\|<\infty$. For finite $A$, $W_A=\sum_k(\varphi_k|_{E_A})\otimes y_k$ and, by Lemma~\ref{l:fdA}, $\|\lambda\chi_A\|_{\D^\times}=\nu(W_A)$. We must show that $\sup\{\nu(W_A):A\subseteq(N,\infty)\}\to0$.

\emph{(N1).} $Y$ is order continuous, hence Dedekind complete. Let $P_A$ be the band projection onto the band generated by $\{u_j:j\in A\}$. Since $W_Ax\in\operatorname{span}\{u_j:j\in A\}$, we have $W_A=P_AW_A=\sum_k(\varphi_k|_{E_A})\otimes P_Ay_k$, so $\nu(W_A)\le\sum_k\|\varphi_k\|\,\|P_Ay_k\|$. For $A\subseteq(N,\infty)$, $\|P_Ay\|\le\|P_{(N,\infty)}y\|$. The bands generated by $\{u_j:j>N\}$ decrease and their intersection is $\{0\}$, so $\|P_{(N,\infty)}y\|\to0$ by order continuity. Dominated convergence gives the claim.

\emph{Conditions \textup{(N2)}--\textup{(N4)}.} Suppose the claim fails. Then there are $\delta>0$ and finite sets $A_1<A_2<\cdots$ with $\|\lambda\chi_{A_n}\|_{\D^\times}>\delta$. By the definition of $\D$, composing with $P_{A_n}$ and with a sign isometry of $E_{A_n}$, there are $S_n:Y\to E_{A_n}$ with $\|S_n\|\le1$, $S_nu_j=\mu_je_j$ for $j\in A_n$ and $S_nu_j=0$ for $j\notin A_n$, such that $\sum_{j\in A_n}\lambda_j\mu_j\ge\delta$. Since $S_nW$ has finite rank,
\begin{equation}\label{e:trSnW}
\sum_k\varphi_k(S_ny_k)=\tr(S_nW)=\sum_{j\in A_n}\lambda_j\mu_j\ge\delta .
\end{equation}

\emph{(N2) and (N3).} By the Banach--Alaoglu theorem, a subnet $(S_\alpha)$ of $(S_n)$ converges in the weak$^*$ operator topology to some $S:Y\to E^{**}$ with $\|S\|\le1$, that is, $(S_\alpha y)(\varphi)\to(Sy)(\varphi)$ for $y\in Y$, $\varphi\in E^*$. For each $j$, $S_nu_j=0$ for large $n$, so $Su_j=0$, and hence $SW=0$. Define $R:E^*\to Y^*$ by $(R\varphi)(y)=(Sy)(\varphi)$. Then $\|R\|\le1$ and $(W^*R\varphi)(x)=(SWx)(\varphi)=0$, so $W^*R=0$. Since $|\varphi_k(S_ny_k)|\le\|\varphi_k\|\,\|y_k\|$, passing to the limit in \eqref{e:trSnW} along the subnet gives
\begin{equation}\label{e:trR}
\sum_k(R\varphi_k)(y_k)\ge\delta .
\end{equation}
Under \textup{(N3)}, $W^*R\varphi=\sum_k(R\varphi)(y_k)\varphi_k$, so $\sum_k R^*k_Yy_k\otimes\varphi_k\in E^{**}\hat\otimes_\pi E^*$ represents the zero operator $W^*R$ on $E^*$. Since $E^*$ has the approximation property, this tensor is $0$ \cite[5.6]{DF}, so its trace $\sum_k(R\varphi_k)(y_k)$ vanishes, contradicting \eqref{e:trR}.

Under \textup{(N2)}, we first note that $\|W-WP_N\|\to0$. Otherwise, as in the proof of (ii), there are $\varepsilon>0$, finite sets $B_1<B_2<\cdots$ and $x_m\in E_{B_m}$ with $\|x_m\|\le1$ and $\|Wx_m\|\ge\varepsilon$. The $Wx_m$ are pairwise disjoint, and a subsequence converges because $W$ is compact; this contradicts Lemma~\ref{l:disj}. Hence $W^*y^*=\lim_NP_N^*W^*y^*$ lies in the closed span of the coordinate functionals $e_j^*$ for every $y^*\in Y^*$. Since $S_ny\in E_{A_n}$, we have $(Sy)(e_j^*)=\lim_\alpha e_j^*(S_\alpha y)=0$, and so $(Sy)(W^*y^*)=0$, that is, $W^{**}S=0$. On the other hand, $W^{**}Sy=\sum_k(Sy)(\varphi_k)\,k_Yy_k=\sum_k(R\varphi_k)(y)\,k_Yy_k$. Thus $\sum_kR\varphi_k\otimes y_k\in Y^*\hat\otimes_\pi Y$ represents the zero operator on $Y$. Since $Y$ has the approximation property, its trace $\sum_k(R\varphi_k)(y_k)$ vanishes, contradicting \eqref{e:trR}.

\emph{(N4).} Put $G_n=S_nW|_{E_{A_n}}:E_{A_n}\to E_{A_n}$.
\begin{itemize}
\item $G_n$ is diagonal with entries $\lambda_j\mu_j$, $j\in A_n$. Since $|\mu_j|\le\|S_nu_j\|\le1$ and the basis is $1$-unconditional, $\|G_n\|\le\max_{j\in A_n}\lambda_j\to0$.
\item $G_n=\sum_ka_{k,n}\otimes b_{k,n}$ with $a_{k,n}=\varphi_k|_{E_{A_n}}$ and $b_{k,n}=S_ny_k$. Moreover $\|a_{k,n}\|\le\|\varphi_k\|$, $\|b_{k,n}\|\le\|y_k\|$, and $\tr G_n=\sum_ka_{k,n}(b_{k,n})\ge\delta$ by \eqref{e:trSnW}.
\end{itemize}
Let $\mathcal U$ be a free ultrafilter and $\tilde E=\prod_{\mathcal U}E_{A_n}$. Put $\tilde a_k=(a_{k,n})_{\mathcal U}\in\tilde E^*$ and $\tilde b_k=(b_{k,n})_{\mathcal U}\in\tilde E$. Then $\sum_k\|\tilde a_k\|\,\|\tilde b_k\|<\infty$. Since the series converge uniformly in $n$ and $\|G_n\|\to0$,
\[
\sum_k\tilde a_k(\tilde x)\,\tilde b_k=\bigl(G_nx_n\bigr)_{\mathcal U}=0\qquad(\tilde x=(x_n)_{\mathcal U}\in\tilde E).
\]
Thus $u=\sum_k\tilde a_k\otimes\tilde b_k\in\tilde E^*\hat\otimes_\pi\tilde E$ represents the zero operator. Since $\tilde E$ has the approximation property, the canonical map $\tilde E^*\hat\otimes_\pi\tilde E\to L(\tilde E)$ is injective \cite[5.6]{DF}, so $u=0$. But the trace of $u$ is
\[
\sum_k\tilde a_k(\tilde b_k)=\lim_{\mathcal U}\sum_ka_{k,n}(b_{k,n})=\lim_{\mathcal U}\tr G_n\ge\delta,
\]
a contradiction.

\emph{(N5).} $\nu(W_A)\le\nu(W_{A\cap J_1})+\nu(W_{A\cap J_2})$. The restrictions of $W$ to $E_{J_1}$ and $E_{J_2}$ are nuclear, and the cases \textup{(N4)} and \textup{(N3)} already proved apply to them.

(iv) Let $W=\sum_k\sigma_k\varphi_k\otimes y_k$ with $\sigma\in\ell_r$, $\|\varphi_k\|\le1$ and $(y_k)$ weakly $r'$-summable. For $A\subseteq(N,\infty)$, $\|\varphi_k|_{E_A}\|=\|\varphi_k\chi_A\|_{E^\times}\le\|\varphi_k\chi_{(N,\infty)}\|_{E^\times}$, which tends to $0$ for each $k$ because $E^\times$ is order continuous. Hence $\nu_r(W_A)\le\|(\sigma_k\|\varphi_k\chi_{(N,\infty)}\|_{E^\times})_k\|_r\,w_{r'}((y_k))\to0$ by dominated convergence in $\ell_r$.
\end{proof}

\begin{remark}\label{r:N}
(a) The proof of (ii) uses only that $Y$ is a Banach lattice. It applies verbatim with $Y$ replaced by $Y^{**}$ and $u_j$ by $k_Yu_j$.

(b) For diagonal maps between sequence spaces, (iii) under \textup{(N1)} and under order continuity of $E^\times$ is essentially due to Garling \cite[Theorems~5, 6]{Ga}. His hypothesis is that $E$ is an AK-space and that $E^\times$ or the target space is an AK-space. Conditions \textup{(N2)} and \textup{(N3)} correspond to the hypothesis of Crone, Fleming and Jessup \cite[Section~4]{CFJ}, who characterize the diagonal nuclear operators between BK-spaces $E\to F$ assuming that $E^*$ or $F$ has the approximation property. We do not know whether (a)$\Rightarrow$(c) holds for $\mathfrak A=\mathfrak I$ without condition \textup{(N)} (Section~\ref{s:open}).

(c) Condition \textup{(N2)} is not implied by the other conditions. Let $Z$ be Szankowski's uniformly convex Banach lattice without the approximation property \cite[Proposition~2]{Sz}. It is a lattice of measurable functions on $[0,1]$ that embeds isometrically into $(\bigoplus L_q)_{\ell_p}$, $1<q<p<\infty$; in particular, it is separable and order continuous. Let $Z_n$ be the sublattice of functions measurable with respect to the $n$-th dyadic $\sigma$-algebra, as in \cite[Section~2]{Sz}. Then $Z_1\subseteq Z_2\subseteq\cdots$ are finite-dimensional, and their union is dense by order continuity. Let $E=(\bigoplus_nZ_n)_{\ell_1}$, with the normalized atoms of the $Z_n$ as unit vectors, and $Y=\ell_\infty$. Then \textup{(N2)} holds and \textup{(N1)} fails.
\begin{itemize}
\item \textup{(N3)} fails. Let $\mathcal U$ be a free ultrafilter on $\N$. The maps $Jz^*=(z^*|_{Z_n})_n$ and $Q\bigl((z_n^*)_n\bigr)(z)=\lim_{\mathcal U}z_n^*(z)$ ($z\in\bigcup_mZ_m$) show that $Z^*$ is $1$-complemented in $E^*=(\bigoplus_nZ_n^*)_{\ell_\infty}$. Since $Z$ fails the approximation property, so do $Z^*$ and $E^*$.
\item \textup{(N4)} fails. Let $A_n$ index the atoms of $Z_n$, so that $E_{A_n}=Z_n$. Choosing $z_n\in Z_n$ with $z_n\to z$, the maps $Iz=(z_n)_{\mathcal U}$ and $P\bigl((x_n)_{\mathcal U}\bigr)=\text{weak-}\lim_{\mathcal U}x_n$ show that $Z$ is $1$-complemented in $\prod_{\mathcal U}Z_n$.
\item \textup{(N5)} fails. If $E_{J_2}^\times$ is order continuous, then $J_2$ meets only finitely many of the blocks $A_n$, and $E_{J_1}$ fails \textup{(N4)} as before.
\end{itemize}
\end{remark}

\begin{lemma}\label{l:bidual}
For maximal $\mathfrak B$ and finitely supported $\mu$, $\|\mu\|_{\D_{\mathfrak B}(Y^{**};F,E)}=\|\mu\|_{\D_{\mathfrak B}(Y;F,E)}$, where in $Y^{**}$ the vectors $k_Yu_j$ are used.
\end{lemma}

\begin{proof}
An extension $S:Y^{**}\to E_A$ restricts to the extension $Sk_Y:Y\to E_A$. Conversely, if $S:Y\to E_A$ is an extension, then $S^{**}:Y^{**}\to E_A^{**}=E_A$ is an extension with $\|S^{**}\|_{\mathfrak B}=\|S\|_{\mathfrak B}$ by \ref{F2}.
\end{proof}

\section{The general reduction}\label{s:gen}
Let $X,Y$ be Banach lattices and $T$ as in \eqref{e:AK}. $X^*$ is Dedekind complete, so the band generated by the atom $\delta_j$, namely $\mathbb R\delta_j$, is a projection band. Let $\widetilde P_j$ be the band projection, and define $c_j\in X^{**}$ by
\[
\widetilde P_j\varphi=c_j(\varphi)\,\delta_j\qquad(\varphi\in X^*).
\]
For finite $A\subseteq J$ put $\widetilde P_A=\sum_{j\in A}\widetilde P_j$.

\begin{lemma}\label{l:cj}
\begin{enumerate}[label=(\alph*)]
\item $c_j\ge0$, $\|c_j\|=1$, $c_j(\delta_i)=\delta_{ij}$, and the $c_j$ are pairwise disjoint in $X^{**}$.
\item $\widetilde P_A^*\xi=\sum_{j\in A}\xi(\delta_j)\,c_j$ for $\xi\in X^{**}$. In particular $\widetilde P_A^*k_Xx=\sum_{j\in A}\delta_j(x)c_j$.
\item Let $\|a\|_E=\|\sum_ja_jc_j\|_{X^{**}}$ and $\|b\|_{E_*}=\|\sum_jb_j\delta_j\|_{X^*}$ for finitely supported $a,b$, and let $E$, $E_*$ be the completions. They are Banach sequence lattices in which the unit vectors form $1$-unconditional normalized bases. Each norms the other under $\langle a,b\rangle=\sum_ja_jb_j$.
\item If $X$ is order continuous, then $c_j=k_Xa_j$, where $a_j$ is the unique atom of $X$ of norm one with $\delta_j(x)a_j=P_{a_j}x$, and $E$ is lattice isometric to the band of $X$ generated by the $a_j$. If $X$ is an AM-space, then $E=c_0$; if $X$ is an AL-space, then $E=\ell_1$.
\end{enumerate}
\end{lemma}

\begin{proof}
(a) $c_j\ge0$ because $\widetilde P_j$ and $\delta_j$ are positive. Since $\|\widetilde P_j\varphi\|\le\|\varphi\|$, we have $\|c_j\|\le1$, and $c_j(\delta_j)=1$. Distinct atoms are disjoint, so $\widetilde P_j\delta_i=0$ for $i\ne j$. For $\varphi\ge0$ the Riesz--Kantorovich formula, with $\psi=\widetilde P_j\varphi$, gives $(c_i\wedge c_j)(\varphi)\le c_i(\widetilde P_j\varphi)+c_j(\varphi-\widetilde P_j\varphi)=0$.

(b) $(\widetilde P_A^*\xi)(\varphi)=\xi(\widetilde P_A\varphi)=\sum_{j\in A}c_j(\varphi)\xi(\delta_j)$.

(c) The $c_j$, resp.\ $\delta_j$, are disjoint and normalized. For $\operatorname{supp}a,\operatorname{supp}b\subseteq A$ we have
$\|\sum a_jc_j\|=\sup_{\|\varphi\|\le1}|\langle\sum a_jc_j,\widetilde P_A\varphi\rangle|$, and $\widetilde P_A\varphi=\sum_{j\in A}c_j(\varphi)\delta_j$ has norm $\le\|\varphi\|$; this gives the first duality. For the second, $\xi(\sum_{j\in A}b_j\delta_j)=(\widetilde P_A^*\xi)(\sum b_j\delta_j)$ with $\|\widetilde P_A^*\xi\|\le\|\xi\|$, and $\widetilde P_A^*\xi\in\operatorname{span}\{c_j\}$ by (b).

(d) If $X$ is order continuous, $\ker\delta_j$ is a closed ideal of codimension one, hence a projection band, and its disjoint complement is spanned by an atom $a_j\ge0$, $\|a_j\|=1$. Writing $P_{a_j}x=\alpha(x)a_j$, we have $\|\alpha\|=1=\alpha(a_j)$ and $\delta_j=\delta_j(a_j)\alpha$, so $\delta_j=\alpha$. Then $P_{a_j}^*\varphi=\varphi(a_j)\delta_j$ is the band projection onto $\mathbb R\delta_j$, so $c_j=k_Xa_j$. If $X$ is an AM-space, $X^*$ is an AL-space, so $E_*=\ell_1$ and, by (c), $E=c_0$. If $X$ is an AL-space, $X^*$ is an AM-space, so $E_*=c_0$ and $E=\ell_1$.
\end{proof}

Thus $E$ is always order continuous with atoms $e_j$, whether or not $X$ is. Let $W:E\to Y$, $We_j=\lambda_ju_j$, and $T_A=\sum_{j\in A}\lambda_j\delta_j\otimes u_j$. With $F$ as in Section~\ref{s:seq}, $\M_{\mathfrak B}=\M_{\mathfrak B}(F,E)$ and $\D_{\mathfrak B}=\D_{\mathfrak B}(Y;F,E)$.

\begin{lemma}\label{l:genW}
$W$ is bounded, $\|W\|\le\|T\|$, and $W$ is a compact disjointness
preserving operator of the form \eqref{e:AK} on the order continuous lattice $E$.
For every maximal Banach operator ideal $\mathfrak A$, $T\in\mathfrak A$ iff
$W\in\mathfrak A$, and $\|T\|_{\mathfrak A}=\|W\|_{\mathfrak A}$.
\end{lemma}

\begin{proof}
Let $G:E\to X^{**}$, $Ge_j=c_j$, an isometry. The series
$T^*y^*=\sum_i\lambda_iy^*(u_i)\delta_i$ converges in norm, so
$(T^{**}c_j)(y^*)=\lambda_jy^*(u_j)$ by Lemma~\ref{l:cj}(a). That is,
\[
T^{**}G=k_YW
\]
on finitely supported vectors. This gives the boundedness of $W$ and, by regularity of $\mathfrak A$
\cite[17.8]{DF} and \ref{F2}, $\|W\|_{\mathfrak A}=\|k_YW\|_{\mathfrak A}\le
\|T^{**}\|_{\mathfrak A}=\|T\|_{\mathfrak A}$. Compactness of $W$ follows in the
same way.

Conversely, let $Q_A:X\to E_A$, $Q_Ax=(\delta_j(x))_{j\in A}$. By
Lemma~\ref{l:cj}(b), $\|Q_Ax\|_E=\|\widetilde P_A^*k_Xx\|\le\|x\|$. Since $T_A=W_AQ_A$,
we get $\|T_A\|_{\mathfrak A}\le\|W\|_{\mathfrak A}$. As $T_{[1,N]}\to T$ in operator
norm, \ref{F3} gives $\|T\|_{\mathfrak A}\le\|W\|_{\mathfrak A}$.
\end{proof}

\begin{theorem}\label{t:gen}
Let $X$, $Y$ be Banach lattices, $T$ as in \eqref{e:AK}, $E$ as in Lemma~\ref{l:cj}, and $\mathfrak A$ a maximal right-accessible Banach operator ideal.
\begin{enumerate}[label=(\alph*)]
\item $T\in\mathfrak A$ iff $\lambda\in\D^\times_{\mathfrak A^*}$, and $\|T\|_{\mathfrak A}=\|\lambda\|_{\D^\times_{\mathfrak A^*}}$.
\item If $\lambda\in(\D^\times_{\mathfrak A^*})_a$, then $T\in\mathfrak A^{\min}$, $\|T\|_{\mathfrak A^{\min}}=\|\lambda\|_{\D^\times_{\mathfrak A^*}}$, and $T_{[1,N]}\to T$ in $\mathfrak A^{\min}$.
\item Conversely, $T\in\mathfrak A^{\min}$ implies $\lambda\in(\D^\times_{\mathfrak A^*})_a$ in each of the following cases: $\mathfrak A$ is injective; $\mathfrak A=\mathfrak I$ and $(E,Y)$ satisfies \textup{(N)}; $\mathfrak A=\mathfrak I_r$ and $E^\times$ is order continuous.
\end{enumerate}
\end{theorem}

\begin{proof}
(a) Lemma~\ref{l:genW} and Theorem~\ref{t:max}.

(b) $\|T_{(N,M]}\|_{\mathfrak A^{\min}}\le\|W_{(N,M]}\|_{\mathfrak A^{\min}}=\|\lambda\chi_{(N,M]}\|_{\D^\times}\to0$ by \ref{F1} and Lemma~\ref{l:fdA}. So $(T_{[1,N]})$ is Cauchy in $\mathfrak A^{\min}$, and its limit is $T$. The norm identity follows from (a) and $\|T\|_{\mathfrak A}\le\|T\|_{\mathfrak A^{\min}}$.

(c) \emph{Injective $\mathfrak A$.} By \ref{F4}, $T=KU$ with $K$ compact and $U\in\mathfrak A$. With $G$ as in the proof of Lemma~\ref{l:genW}, $k_YW=T^{**}G=K^{**}(U^{**}G)$, where $K^{**}$ is compact and $U^{**}G\in\mathfrak A$ by \ref{F2}. Apply Theorem~\ref{t:min}(ii) to $k_YW:E\to Y^{**}$ (Remark~\ref{r:N}(a)) and use Lemma~\ref{l:bidual}.

\emph{$\mathfrak A=\mathfrak I$ or $\mathfrak I_r$.} We show that $W$ is nuclear (resp.\ $r$-nuclear) with $\nu(W)\le\nu(T)$ (resp.\ $\nu_r(W)\le\nu_r(T)$). Then Theorem~\ref{t:min}(iii), (iv) applies to $W$. Let $T=\sum_k\psi_k\otimes y_k$ with $\psi_k\in X^*$, $y_k\in Y$. By the proof of Lemma~\ref{l:genW}, $k_YWe_j=T^{**}c_j=\sum_kc_j(\psi_k)\,k_Yy_k$. Define $\varphi_k\in E^*$ by $\varphi_k(a)=\langle Ga,\psi_k\rangle$, so $\|\varphi_k\|\le\|\psi_k\|$. Then $We_j=\sum_k\varphi_k(e_j)y_k$ for all $j$, hence $W=\sum_k\varphi_k\otimes y_k$. The $r$-nuclear case is identical.
\end{proof}

No order continuity of $X$ or $Y$ is needed. Only the space $E$ depends on $X$: it is the sequence lattice of the coordinate functionals of the atoms $\delta_j$, which lie in $X^{**}$ and need not lie in $X$.

\begin{corollary}\label{c:ideals}
Let $X,Y$ be Banach lattices and $T$ as in \eqref{e:AK}.
\begin{enumerate}[label=(\alph*)]
\item $T$ is integral iff $\lambda\in\D^\times$, and $i(T)=\|\lambda\|_{\D^\times}$. If $\lambda\in(\D^\times)_a$, then $T$ is nuclear and $\nu(T)=i(T)=\|\lambda\|_{\D^\times}$. If $(E,Y)$ satisfies \textup{(N)}, then conversely every nuclear $T$ has $\lambda\in(\D^\times)_a$.
\item $T$ is $r$-integral iff $\lambda\in\D^\times_{\Pi_{r'}}$, with $i_r(T)=\|\lambda\|_{\D^\times_{\Pi_{r'}}}$. If $\lambda\in(\D^\times_{\Pi_{r'}})_a$, then $T$ is $r$-nuclear with the same norm. If $E^\times$ is order continuous, then conversely every $r$-nuclear $T$ has $\lambda\in(\D^\times_{\Pi_{r'}})_a$.
\item $T$ is $p$-summing iff $D_\lambda:E\to F$ is $p$-summing, and $\pi_p(T)=\pi_p(D_\lambda:E\to F)=\|\lambda\|_{\M^\times_{\mathfrak I_{p'}}}$; cf.\ \cite[Theorems~7 and~8]{Ga}.
\end{enumerate}
\end{corollary}

\begin{proof}
(a), (b) are Theorem~\ref{t:gen} for $\mathfrak I$ and $\mathfrak I_r$ \cite[22.2, 22.3]{DF}. (c) $\Pi_p$ is maximal and injective, and $W=VD_\lambda$ with $V$ an isometric embedding. So $\pi_p(T)=\pi_p(W)=\pi_p(D_\lambda)$ by Lemma~\ref{l:genW}, and $\pi_p(D_\lambda)=\sup_A\pi_p(D_A)=\|\lambda\|_{\M^\times_{\Pi_p^*}}$ by Lemma~\ref{l:fdA} and \ref{F3}.
\end{proof}

So for $p$-summing operators only the lattices $E$ and $F$ matter, not the position of $F$ in $Y$. For $r=2$, also $\M_{\Pi_2}=\D_{\Pi_2}$ isometrically. Indeed, by the Pietsch factorization a $2$-summing $S:F\to E$ factors through a subspace of an $L_2$-space, which is $1$-complemented, and through an injective $L_\infty$-space, so it extends to $Y$ with the same $2$-summing norm \cite[Theorem~4.15]{DJT}. Hence $T$ is $2$-nuclear if $\lambda\in(\M_{\Pi_2}(F,E)^\times)_a$, and conversely when $E^\times$ is order continuous.

The modulus of $T$ behaves in the same way as $T$ in every ideal considered here. By \cite{AK}, $|T|$ exists, and
\begin{equation}\label{e:modT}
|T|=\sum_{j\in J}\lambda_j\,\delta_j\otimes|u_j| .
\end{equation}
Thus $|T|$ has the same atoms $\delta_j$, the same coefficients $\lambda_j$, and the disjoint vectors $|u_j|$ in place of $u_j$.

\begin{corollary}\label{c:modulus}
Let $X,Y$ be Banach lattices and $T$ as in \eqref{e:AK}.
\begin{enumerate}[label=(\alph*)]
\item For every maximal Banach operator ideal $\mathfrak A$, $T\in\mathfrak A$ iff $|T|\in\mathfrak A$, and $\||T|\|_{\mathfrak A}=\|T\|_{\mathfrak A}$.
\item Let $\mathfrak A$ be maximal and right-accessible. If $\lambda\in(\D^\times_{\mathfrak A^*})_a$, then $T,|T|\in\mathfrak A^{\min}$ and $\||T|\|_{\mathfrak A^{\min}}=\|T\|_{\mathfrak A^{\min}}$. In the cases of Theorem~\ref{t:gen}(c), $T\in\mathfrak A^{\min}$ iff $|T|\in\mathfrak A^{\min}$.
\item If the band of $Y$ generated by $\{u_j^-\}$ is a projection band (e.g.\ if $Y$ has the principal projection property, since this band is generated by $\sum_j2^{-j}u_j^-$), then $|T|=MT$ and $T=M|T|$ for an isometry $M$ of $Y$ with $|My|=|y|$. Hence $T\in\mathfrak A$ iff $|T|\in\mathfrak A$, with equal norms, for every Banach operator ideal $\mathfrak A$.
\end{enumerate}
In particular, $T$ and $|T|$ have the same integral, $r$-integral and $p$-summing norms, and the same nuclear and $r$-nuclear norms whenever $\lambda\in(\D^\times)_a$, resp.\ $\lambda\in(\D^\times_{\Pi_{r'}})_a$.
\end{corollary}

\begin{proof}
Let $B$ be the band of $Y^{**}$ generated by $\{u_j^-:j\in J\}$, let $P$ be its band projection, and put $M=I-2P$. Then $|Mz|=|z|$, so $M$ is an isometry of $Y^{**}$ (not a lattice homomorphism), and $M^2=I$. Since $u_j^+$ is disjoint from every $u_i^-$, we have $Pu_j^+=0$ and $Pu_j^-=u_j^-$. Hence $M|u_j|=u_j$ and $Mu_j=|u_j|$ (identifying $Y$ with $k_Y(Y)$).

(a) The series \eqref{e:AK} and \eqref{e:modT} converge in operator norm, so $Mk_YT=k_Y|T|$ and $Mk_Y|T|=k_YT$. Maximal ideals are regular, i.e.\ $\|S\|_{\mathfrak A}=\|k_YS\|_{\mathfrak A}$ \cite[17.8]{DF}. Therefore $\||T|\|_{\mathfrak A}=\|Mk_YT\|_{\mathfrak A}\le\|T\|_{\mathfrak A}$, and symmetrically.

(b) $T$ and $|T|$ have the same $E$ and the same $\lambda$. They also have the same $F$, since $|\sum_jt_ju_j|=|\sum_jt_j|u_j||$ by disjointness. We claim that $\D_{\mathfrak B}(Y;F,E)$ is the same for $(u_j)$ and for $(|u_j|)$, isometrically, for every maximal $\mathfrak B$. Let $A$ be finite and $S\in\mathfrak B(Y,E_A)$ with $Su_j=\mu_je_j$ for all $j$. Then $S'=S^{**}Mk_Y:Y\to E_A^{**}=E_A$ satisfies $S'|u_j|=S^{**}k_Yu_j=\mu_je_j$, and $\|S'\|_{\mathfrak B}\le\|S\|_{\mathfrak B}$ by \ref{F2}. The converse is the same argument with the roles of $u_j$ and $|u_j|$ exchanged. Now apply Theorem~\ref{t:gen}(b), (c) with $\mathfrak B=\mathfrak A^*$; the hypotheses in Theorem~\ref{t:gen}(c) concern only $E$, $Y$ and $\mathfrak A$, which are the same for $T$ and $|T|$.

(c) Then $M=I-2P$ can be formed in $Y$, with $P$ the band projection onto that band. Then $|T|=MT$ and $T=M|T|$ directly, and the ideal property gives the claim.
\end{proof}

For general operators nothing of this kind holds: a compact operator between Banach lattices may have a modulus that is not compact \cite[Example~5.6]{AB}. For compact disjointness preserving operators, compactness of $|T|$ is part of \cite{AK}: by \eqref{e:modT}, $|T|$ is even a norm limit of finite rank operators. Corollary~\ref{c:modulus} extends this to all the operator ideals considered here.

\begin{example}\label{e:gen}
(a) \emph{Sequence lattices.} Let $X$ be a Banach sequence lattice containing the normalized unit vectors, and let $\delta_j=e_j^*$. Then $\widetilde P_j=P_{e_j}^*$, so $c_j=k_Xe_j$, and $E$ is the closed span $X_0$ of the unit vectors in $X$. Hence $W=T|_{X_0}$, and $\|T\|_{\mathfrak A}=\|T|_{X_0}\|_{\mathfrak A}$ for every maximal $\mathfrak A$. Examples: $X=\ell_\infty$ with $X_0=c_0$; an Orlicz sequence space $\ell_{E_*}$ without $\Delta_2$, with $X_0=h_{E_*}$.

(b) \emph{Atoms not coming from $X$.} For $X=\ell_\infty=C(\beta\N)$, the atoms of $X^*$ are the point masses on $\beta\N$. For points of $\beta\N\setminus\N$, $c_j=\chi_{\{k_j\}}\notin k_X(X)$. Since $X$ is an AM-space, $E=c_0$ for every choice of the $\delta_j$.
\end{example}

\section{Multipliers versus extensions}\label{s:kappa}
For finite $A\subseteq J$ let $\kappa_A$ be the relative projection constant of $\operatorname{span}\{u_j:j\in A\}$ in $Y$, i.e.\ the least $\|R\|$ over operators $R:Y\to F_A$ with $Ru_j=e_j$ ($j\in A$). Put $\kappa=\sup_A\kappa_A\in[1,\infty]$. By Lemma~\ref{l:avg} we may assume $Ru_j=0$ for $j\notin A$. Composing such $R$ with $D_\mu$ gives
\begin{equation}\label{e:MD}
\|\mu\|_{\M_{\mathfrak B}}\le\|\mu\|_{\D_{\mathfrak B}}\le
\kappa_A\|\mu\|_{\M_{\mathfrak B}}\qquad(\operatorname{supp}\mu\subseteq A).
\end{equation}

\begin{corollary}\label{c:main}
Let $T$ be as in \eqref{e:AK}. If $\lambda\in(\M(F,E)^\times)_a$, then $T$ is nuclear and $\nu(T)\le\|\lambda\|_{\M(F,E)^\times}$. If $T$ is nuclear, then $\|\lambda\chi_A\|_{\M^\times}\le\kappa_A\,\nu(T)$ for every finite $A$. If $\kappa<\infty$ and $(E,Y)$ satisfies \textup{(N)}, then $T$ is nuclear iff $\lambda\in(\M^\times)_a$, and
\[
\nu(T)\le\|\lambda\|_{\M(F,E)^\times}\le\kappa\,\nu(T).
\]
\end{corollary}

\begin{proof}
By \eqref{e:MD}, $\|\cdot\|_{\D^\times}\le\|\cdot\|_{\M^\times}\le\kappa\|\cdot\|_{\D^\times}$ on sequences supported in $A$. Apply Theorem~\ref{t:gen}.
\end{proof}

$\kappa=1$ whenever the span of every finite disjoint family in $Y$ is $1$-complemented. This holds for $Y=L_q(\eta)$, $1\le q<\infty$ \cite[Lemma~1.b.9]{LT2}, and for every AM-space $Y$ (e.g.\ $C(L)$, $\ell_\infty$, $c_0$): there the span of $n$ disjoint normalized elements is isometric to $\ell_\infty^n$, which is $1$-injective. By Ando's theorem \cite[Theorem~1.b.8]{LT2}, $L_p$-spaces and $c_0(\Gamma)$ are the only Banach lattices in which \emph{every} closed sublattice is the range of a positive contractive projection. In general $\D$ depends on the position of the $u_j$ in $Y$, as Example~\ref{e:gap} below shows. It rests on the following lemma.

\begin{lemma}\label{p:kappa}
Fix $k\ge2$, let $\Gamma=\{e_1,\dots,e_k,\mathbf 1/\sqrt k\}\subseteq\mathbb R^k$, and let $Y_k=\ell_\infty^{k+1}(\ell_1^k)$, i.e.\ $\mathbb R^{k\times\Gamma}$ with coordinates $(j,\varphi)$ and norm $\|y\|=\max_{\varphi\in\Gamma}\sum_{j=1}^k|y_{j,\varphi}|$. Put $u_j=\sum_{\varphi\in\Gamma}\varphi_j\,e_{(j,\varphi)}$; thus $u_j$ has entry $1$ at $(j,e_j)$ and $k^{-1/2}$ at $(j,\mathbf 1/\sqrt k)$. The $u_j$ are disjoint, $\|u_j\|=1$,
\[
\Bigl\|\sum_jt_ju_j\Bigr\|=\max\Bigl(\max_j|t_j|,\ k^{-1/2}\sum_j|t_j|\Bigr),
\]
and every projection $P$ of $Y_k$ onto $G_k=\operatorname{span}\{u_j\}$ satisfies $\|P\|\ge k/(2\sqrt k-1)\ge\sqrt k/2$.
\end{lemma}

\begin{proof}
\emph{Diagonalization.} Let $B_j$ be the band generated by $u_j$ (the
coordinates $(j,e_j)$ and $(j,\mathbf 1/\sqrt k)$). For signs
$\varepsilon\in\{\pm1\}^k$ let $M_\varepsilon=\sum_j\varepsilon_jP_{B_j}+P_{\rm
rest}$, an isometry with $M_\varepsilon u_j=\varepsilon_ju_j$. Write
$Py=\sum_if_i(y)u_i$. Then $\bar P=\mathbb E_\varepsilon M_\varepsilon P
M_\varepsilon$ is a projection onto $G_k$ with $\|\bar P\|\le\|P\|$
(an average of projections $M_\varepsilon PM_\varepsilon$ of norm
$\|P\|$), and $\bar Py=f_j(y)u_j$ for $y\in B_j$.
Let $\alpha_j,\beta_j\in\mathbb R$ be the coefficients of $f_j$ at $(j,e_j)$
and at $(j,\mathbf 1/\sqrt k)$. Since $u_j$ vanishes elsewhere,
$\alpha_j+\beta_j/\sqrt k=f_j(u_j)=1$.

\emph{Test vectors.} For $y=\sum_je_{(j,e_j)}$ we have $\|y\|=1$ (each column
$e_j$ contains a single $1$) and $\bar Py=\sum_j\alpha_ju_j$, so
$\|P\|\ge k^{-1/2}\sum_j|\alpha_j|\ge\sqrt k\,\bar\alpha$, where $\bar\alpha$
is the mean of the $\alpha_j$. For fixed $j$ and
$y=e_{(j,e_j)}+e_{(j,\mathbf 1/\sqrt k)}\in B_j$ we have $\|y\|=1$ and
$\bar Py=(\alpha_j+\beta_j)u_j$, so $\|P\|\ge|\sqrt k-\alpha_j(\sqrt k-1)|$;
averaging over $j$ gives $\|P\|\ge\sqrt k-\bar\alpha(\sqrt k-1)$. If
$\bar\alpha\le0$ this is $\ge\sqrt k$. Otherwise the larger of the two
bounds is at least its value at the crossing point
$\bar\alpha=\sqrt k/(2\sqrt k-1)$, which is $k/(2\sqrt k-1)$.
\end{proof}

\begin{example}\label{e:gap}
\emph{A nuclear lattice homomorphism with $\lambda\notin\M(F,E)^\times$.}
Let $F_k=G_k$ with the norm of Lemma~\ref{p:kappa}, viewed as a lattice with
atoms $e_j$, and let $V_k:F_k\to Y_k$, $e_j\mapsto u_j$, be the lattice
isometric embedding. Let $X=(\bigoplus_kF_k)_{\ell_2}$,
$Y=(\bigoplus_kY_k)_{\ell_2}$ and
\[
T=\bigoplus_kc_kV_k,\qquad c_k=k^{-7/4}.
\]
Both lattices are reflexive. $T$ is a lattice homomorphism with
$E=F=(\bigoplus_kF_k)_{\ell_2}$ and $\lambda=c_k$ on the $k$-th block.
\begin{itemize}[leftmargin=*]
\item $\lambda\notin\M(F,E)^\times$: $D_{\mathbf 1}=\mathrm{id}$ has norm
$1$, so $\|\lambda\|_{\M^\times}\ge\sum_kkc_k=\sum_kk^{-3/4}=\infty$.
\item $T$ is nuclear. Write $V_k=A_k+B_k$, where $A_k$ keeps the
coordinates $(j,e_j)$ and $B_k$ the column $\mathbf 1/\sqrt k$.
  \begin{itemize}
  \item $A_k$ factors as $F_k\xrightarrow{\mathrm{id}}\ell_\infty^k
  \hookrightarrow Y_k$ (an isometric embedding), and $B_k$ as
  $k^{-1/2}\bigl(F_k\xrightarrow{\mathrm{id}}\ell_1^k\hookrightarrow Y_k\bigr)$.
  \item By Lemma~\ref{l:fdA} (with $\mathfrak A=\mathfrak I$) applied to these diagonal maps,
  $\nu(\mathrm{id}:F_k\to\ell_\infty^k)=\sqrt k$ and
  $\nu(\mathrm{id}:F_k\to\ell_1^k)=k$.
  \item Hence $\nu(V_k)\le2\sqrt k$ and
  $\nu(T)\le2\sum_k\sqrt k\,c_k=2\sum_kk^{-5/4}<\infty$.
  \end{itemize}
\end{itemize}
By Theorem~\ref{t:gen}(a), $\|\lambda\|_{\D^\times}=i(T)\le\nu(T)<\infty$. This is possible because the extension norm of $D_{\mathbf 1}$ on the $k$-th block is at least $\kappa(G_k,Y_k)\ge\sqrt k/2$, so $\|\cdot\|_{\D}$ is much larger than $\|\cdot\|_{\M}$ on these blocks.
\end{example}

\begin{proposition}\label{p:kappacompl}
\begin{enumerate}[label=(\alph*)]
\item If $R$ is a projection of $Y$ onto $[u_j]$, then $\kappa\le\|R\|$.
\item If $Y$ is reflexive and $\kappa<\infty$, then there is a projection $P$ of
$Y$ onto $[u_j]$ with $\|P\|\le\kappa$.
\end{enumerate}
Without reflexivity (b) fails: for $Y=\ell_\infty$ and $u_j=e_j$ we have
$\kappa=1$, but $[u_j]=c_0$ is not complemented (Phillips' theorem).
\end{proposition}

\begin{proof}
(a) Compose $R$ with the basis projection of $[u_j]\cong F$ onto $F_A$ (norm
one). (b) By Lemma~\ref{l:avg} with $\mathfrak B=L$, for every finite $A$ and
$\varepsilon>0$ there is $R_A:Y\to F_A$ with $\|R_A\|\le\kappa+\varepsilon$,
$R_Au_j=e_j$ for $j\in A$ and $R_Au_j=0$ for $j\notin A$. Then
$P_A=VR_A$ is a projection onto $\operatorname{span}\{u_j:j\in A\}$. Since $Y$
is reflexive, bounded sets in $L(Y)$ are relatively compact in the weak
operator topology; a cluster point $P$ of $(P_A)$ along the finite sets
directed by inclusion satisfies $Pu_j=u_j$ for all $j$, $P(Y)\subseteq[u_j]$
and $\|P\|\le\kappa+\varepsilon$, so $P$ is a projection onto $[u_j]$.
\end{proof}

\begin{proposition}\label{p:kappari}
Let $Y$ be a rearrangement invariant function space on $[0,1]$ or $[0,\infty)$
(in the sense of \cite[Section~2.a]{LT2}), and let $u_j=\sigma_j\chi_{B_j}/
\varphi_Y(|B_j|)$ with disjoint sets $B_j$ of finite measure and
$|\sigma_j|=1$. Then $\kappa=1$, so $\D=\M(F,E)$ isometrically, where
$\|t\|_F=\bigl\|\sum_jt_j\chi_{B_j}/\varphi_Y(|B_j|)\bigr\|_Y$.
\end{proposition}

\begin{proof}
Multiplication by $\bar\sigma=\sum_j\sigma_j^{-1}\chi_{B_j}+\chi_{\rm rest}$ is an
isometry, so we may assume $\sigma_j=1$. For finite $A$, the conditional
expectation $\mathbb E$ with respect to the $\sigma$-algebra generated by
the sets $B_j$, $j\in A$, and all measurable subsets of the complement of
$\bigcup_{j\in A}B_j$ has
norm one \cite[Theorem~2.a.4]{LT2}; cf.\ \cite[p.~5869]{FHSTT}. Then
$y\mapsto\mathbb E(y\chi_{\bigcup_AB_j})=\sum_{j\in A}|B_j|^{-1}
\int_{B_j}y\,\chi_{B_j}$ is a projection of norm one onto
$\operatorname{span}\{u_j:j\in A\}$.
\end{proof}

\begin{remark}\label{r:kappalit}
\emph{When is $\kappa$ finite?} Proposition~\ref{p:kappacompl} relates $\kappa$ to the complementation of disjoint sequences, which has been studied extensively; we mention only a few results. In a $p$-convex, $p$-disjointly homogeneous Banach lattice ($1<p<\infty$) every normalized disjoint sequence has a subsequence with complemented span \cite[Corollaries~4.13, 4.14]{FHSTT}. On the other hand, $\kappa=\infty$ occurs for natural spaces. Hern\'andez and Semenov \cite[Theorem~4]{HS10} construct a disjoint sequence in $L_{q,1}[0,1]$, $1<q<\infty$, whose finite dyadic blocks are not uniformly complemented (see also \cite[Lemma~3]{BrS00}). In the minimal Orlicz sequence spaces of Lindenstrauss and Tzafriri \cite[Examples~4.c.6, 4.c.7]{LT1}, and in the Orlicz function spaces of Hern\'andez and Peirats \cite{HP86}, which are reflexive, some disjoint sequences span uncomplemented copies of $\ell_p$, so $\kappa=\infty$ by Proposition~\ref{p:kappacompl}(b).
\end{remark}

\section{AM-spaces and weighted composition operators on $C(K)$}\label{s:CK}
In this section $X$ is an AM-space, so $E=c_0$ by Lemma~\ref{l:cj}(d). The main example is $X=C(K)$. There the atoms of $C(K)^*=M(K)$ of norm one are the point masses, and \eqref{e:AK} reads
\begin{equation}\label{e:CK}
T=\sum_{j\in J}\lambda_j\,\delta_{k_j}\otimes u_j ,\qquad
Tf=\sum_j\lambda_jf(k_j)\,u_j ,
\end{equation}
with pairwise distinct $k_j\in K$.

\begin{lemma}\label{l:Dc0}
$\|\mu\|_{\D(Y;F,c_0)}=\|\mu\|_\infty$ for every finitely supported $\mu$.
\end{lemma}

\begin{proof}
Any extension $S$ satisfies $\|S\|\ge\max_j\|Su_j\|=\|\mu\|_\infty$. Conversely, let $A$ be finite
and let $P_j$ be the band projection of $Y^{**}$ onto the band generated by
$u_j$, $j\in A$. For each $j\in A$ choose $f^{(j)}\in Y^*$ with $\|f^{(j)}\|=1=f^{(j)}(u_j)$ and put $f_j(y)=\langle P_jk_Yy,f^{(j)}\rangle$. Then $\|f_j\|\le1$, $f_j(u_j)=1$ and
$f_j(u_i)=0$ for $i\ne j$. The operator $Sy=(\mu_jf_j(y))_{j\in A}$ extends $D_\mu$, and
$\|S\|\le\|\mu\|_\infty$.
\end{proof}

\begin{corollary}\label{c:AM}
Let $X$ be an AM-space, e.g.\ $C(K)$, $C_0(\Omega)$ or $c_0(\Gamma)$, and let $Y$ be an arbitrary Banach lattice. Then a compact disjointness preserving $T:X\to Y$ is nuclear iff it is integral iff $\sum_j\lambda_j<\infty$, and $\nu(T)=i(T)=\sum_j\lambda_j$.
\end{corollary}

\begin{proof}
$E=c_0$, so by Lemma~\ref{l:Dc0}, $\D^\times=\ell_1=(\ell_1)_a$. Apply Corollary~\ref{c:ideals}(a). For $X=C(K)$ the lower bound can also be seen directly. With $f_j$ as in Lemma~\ref{l:Dc0} and Urysohn functions $g_j$ with disjoint supports and $g_j(k_i)=\delta_{ij}$ ($i,j\in A$), the operator $S=\sum_{j\in A}f_j\otimes g_j:Y\to C(K)$ has $\|S\|\le1$ and $\tr(ST)=\sum_{j\in A}\lambda_j$.
\end{proof}

So for nuclearity and integrality the target $Y$ plays no role: the $\ell_1$-structure of the atoms in $X^*$ decides everything. This is the reverse of the situation for $E=\ell_1$ in Section~\ref{s:l1}, where $\D$ depends strongly on $Y$.

\subsection{$p$-summing, $r$-integral and $r$-nuclear operators}
By Corollary~\ref{c:ideals}(c),
\[
\pi_p(T)=\pi_p\bigl(D_\lambda:c_0(J)\to F\bigr),
\]
which depends only on the lattice $F$ spanned by the $u_j$. The unit vectors of $c_0$ are weakly
$p$-summable with weak $\ell_p$-norm $1$. If $\iota_p:\ell_p\to F$ denotes the formal
identity, then $D_\lambda=\iota_p\circ D_\lambda^{(p)}$, where $D^{(p)}_\lambda:c_0\to\ell_p$ has
$\pi_p(D^{(p)}_\lambda)=\|\lambda\|_p$. Hence
\begin{equation}\label{e:CKpi}
\|\lambda\|_p\le\pi_p(T)\le\|\iota_p\|\,\|\lambda\|_p .
\end{equation}
In particular $\pi_p(T)=\|\lambda\|_p$ whenever the $u_j$ satisfy an upper
$p$-estimate with constant $1$, e.g.\ for $Y=C(L)$, where $F=c_0$, and for $Y=L_q$ with
$q\ge p$, where $F=\ell_q$. Otherwise this is a diagonal problem $c_0\to F$ of the kind
studied by Garling \cite{Ga}.

For $r$-integral operators, $\mathfrak I_r^*=\Pi_{r'}$, and for finitely
supported $\mu$ we have
\[
\|\mu\|_{\M_{\Pi_{r'}}(F,c_0)}\le\|\mu\|_{\D_{\Pi_{r'}}}\le\|\mu\|_{r'} .
\]
The right inequality uses the extension $S=D_\mu\circ(f_j)_j$ of
Lemma~\ref{l:Dc0}, which factors through $\ell_\infty^A$, together with
$\pi_{r'}(D_\mu:\ell_\infty^A\to\ell_\infty^A)=\|\mu\|_{r'}$. Passing to K\"othe duals reverses the inequalities. By
Corollary~\ref{c:ideals}(b),
\[
\|\lambda\|_r\le i_r(T)\le\|\lambda\|_{\M_{\Pi_{r'}}(F,c_0)^\times},
\]
and the same bounds hold for $\nu_r(T)$ when $T$ is $r$-nuclear. If $F=c_0$, the left
inequality for $\mu$ is also an equality, by the argument for \eqref{e:CKpi}:
the unit vectors of $c_0^A$ have weak $\ell_{r'}$-norm $1$. Then all three
quantities coincide.

\subsection{Weighted composition operators $C(K)\to C(L)$}
A disjointness preserving operator $T:C(K)\to C(L)$ is a weighted composition
operator $Tf=u\cdot(f\circ\varphi)$, where $u\in C(L)$ and
$\varphi:\operatorname{coz}u\to K$ is continuous (see \cite{AK} and the references
there). Since $T^*\delta_x=u(x)\delta_{\varphi(x)}$ and
$\|\delta_a-\delta_b\|=2$ for $a\ne b$, the map $x\mapsto T^*\delta_x$ is norm
continuous if and only if $\varphi$ is locally constant on $\operatorname{coz}u$.
So $T$ is compact if and only if $\varphi$ is locally constant on $\operatorname{coz}u$. Here we use the
criterion of \cite[Theorem~VI.7.1]{DS}: an operator into $C(L)$ is compact iff
$x\mapsto T^*\delta_x$ is norm continuous. For $K=L$ and $\varphi$ defined on all of $K$, this is
Kamowitz's theorem \cite[Theorem~A(1) and Proposition~1]{Ka}, stated there as
follows: every connected component of $\operatorname{coz}u$ has an open neighbourhood on which
$\varphi$ is constant. Constancy on the components alone does not suffice
\cite[example after Proposition~2]{Ka}. If $T$ is compact,
every set $\{|u|\ge\varepsilon\}$ is covered by finitely many open sets on which
$\varphi$ is constant. Hence $\varphi(\operatorname{coz}u)=\{k_1,k_2,\dots\}$ is
countable. The fibres $U_j=\varphi^{-1}(k_j)$ are open, pairwise disjoint and
relatively clopen in $\operatorname{coz}u$. The functions $u\chi_{U_j}$ are continuous,
because $u=0$ on $\partial U_j$, and
\begin{equation}\label{e:wco}
T=\sum_j\delta_{k_j}\otimes u\chi_{U_j},\qquad
\lambda_j=\|u\chi_{U_j}\|_\infty=\sup\{|u(x)|:\varphi(x)=k_j\}.
\end{equation}
This is \eqref{e:CK} with $u_j=\lambda_j^{-1}u\chi_{U_j}$.

\begin{corollary}\label{c:wco}
Let $T=uC_\varphi:C(K)\to C(L)$ be compact, written as in \eqref{e:wco} with $\lambda_j=\sup\{|u(x)|:\varphi(x)=k_j\}$. Then:
\begin{enumerate}[label=(\alph*)]
\item $\nu(T)=i(T)=\pi_1(T)=\sum_j\lambda_j$;
\item $\pi_p(T)=\|\lambda\|_p$ for $1\le p<\infty$;
\item for $1\le r<\infty$, $T$ is $r$-integral iff it is $r$-nuclear iff
$\lambda\in\ell_r$, and $i_r(T)=\nu_r(T)=\|\lambda\|_r$;
\item if $K=L$ and $T$ is nuclear, then $\tr T=\sum\{u(x):x\in\operatorname{coz}u,\
\varphi(x)=x\}$. The sum is over the fixed points of $\varphi$ in
$\operatorname{coz}u$, of which each fibre $U_j$ contains at most one, namely $k_j$, and it
converges absolutely.
\end{enumerate}
\end{corollary}

\begin{proof}
Here $F=c_0$ isometrically, since $\|\sum_ja_ju_j\|_\infty=\max_j|a_j|$.
(a), (b) follow from Corollary~\ref{c:AM} and \eqref{e:CKpi}. (c) follows from
Corollary~\ref{c:ideals}(b) and the preceding subsection, since $\|\mu\|_{\D_{\Pi_{r'}}}=
\|\mu\|_{r'}$ when $F=c_0$, and $(\ell_r)_a=\ell_r$. (d) $C(K)$ has the
approximation property, so the trace is defined on nuclear operators. It equals
$\sum_j(u\chi_{U_j})(k_j)$, and $(u\chi_{U_j})(k_j)\ne0$ iff $k_j\in U_j$, i.e.\
$\varphi(k_j)=k_j\in\operatorname{coz}u$.
\end{proof}

By \cite[Theorem~A(2)]{Ka}, the nonzero spectrum of a compact $uC_\varphi$ on $C(K)$ is
$\{\lambda:\lambda^n=u(c)u(\varphi(c))\cdots u(\varphi^{n-1}(c))\}$, where $c$ runs over the fixed points of
$\varphi$ of order $n$. A periodic orbit of order $n\ge2$ contributes a full set of $n$-th roots,
whose sum is $0$, and the fixed points of order $1$ contribute exactly the terms of
(d). By Theorem~\ref{t:spec}, each orbit contributes with multiplicity one, so (d) is
the sum of the eigenvalues. It converges absolutely, with $\sum|\mu_k|\le\nu(T)$
(Theorem~\ref{t:trace}).

\begin{example}\label{e:wco01}
Let $K=L=[0,1]$, let $\operatorname{coz}u=\bigcup_mI_m$ be a disjoint union of
open intervals, and let $\varphi\equiv k_{n(m)}$ on $I_m$. Then $T=uC_\varphi$ is compact, and
\[
\nu(T)=\sum_n\ \sup_{m:\,n(m)=n}\ \|u|_{I_m}\|_\infty .
\]
What matters is the fibre, not the component. If $\varphi$ takes a single value on
$\operatorname{coz}u$, then $T$ has rank one and $\nu(T)=\|u\|_\infty$, however
many intervals there are. If the values $k_{n(m)}$ are pairwise distinct, then
$\nu(T)=\sum_m\|u|_{I_m}\|_\infty$, which can be infinite for a compact $T$.
\end{example}

\section{The case $E=\ell_1$}\label{s:l1}
When $E=\ell_1$, for instance when $X=\ell_1$ or $X$ is an AL-space, the space $\D$ can be computed for every $Y$. The condition then becomes a condition on the series $\sum_j\lambda_ju_j$ in $Y$.

\begin{proposition}\label{p:l1}
Let $E=\ell_1$, and let $T$ be as in
\eqref{e:AK}. For every finite $A$,
\[
\|\lambda\chi_A\|_{\D^\times}=\Bigl\|\sum_{j\in A}\lambda_ju_j\Bigr\|_Y.
\]
Consequently, for every Banach lattice $Y$:
\begin{enumerate}[label=(\alph*)]
\item $T$ is integral iff the partial sums $s_n=\sum_{j\le n}\lambda_ju_j$
are bounded, and then $i(T)=\sup_n\|s_n\|$;
\item $T$ is nuclear iff $\sum_j\lambda_ju_j$ converges in norm, and then
$\nu(T)=\bigl\|\sum_j\lambda_ju_j\bigr\|$. (Necessity uses condition \textup{(N3)}, which holds for $E=\ell_1$.) For diagonal operators from $\ell_1$ into a BK-space with an unconditional basis, (b) is due to Crone, Fleming and Jessup \cite[Section~5]{CFJ}.
\end{enumerate}
\end{proposition}

\begin{proof}
Let $y_A=\sum_{j\in A}\lambda_ju_j$; by disjointness $\|y_A\|=\|\sum_{j\in A}
\varepsilon_j\lambda_ju_j\|$ for all signs. If $S:Y\to\ell_1$ satisfies
$Su_j=\mu_je_j$, then $Sy_A=\sum_{j\in A}\lambda_j\mu_je_j$, so
$\sum_{j\in A}|\lambda_j\mu_j|=\|Sy_A\|_1\le\|S\|\,\|y_A\|$; hence
$\|\lambda\chi_A\|_{\D^\times}\le\|y_A\|$.

Conversely, take $0\le g\in Y^*$ with $\|g\|=1$ and $g(|y_A|)=\|y_A\|$. In the
Dedekind complete lattice $Y^{**}$ let $B_j^\pm$ be the bands generated by
$u_j^\pm$, $j\in A$, with band projections $P_j^\pm$, and define $g_j\in Y^*$
by $g_j(y)=g(P_j^+y-P_j^-y)$; here $Y\subseteq Y^{**}$ and $g$ acts on
$Y^{**}$ as an element of $Y^{***}$. The bands are pairwise disjoint, so
$\sum_{j\in A}|g_j(y)|\le g(|y|)\le\|y\|$. Thus $S=\sum_{j\in A}g_j\otimes
e_j:Y\to\ell_1$ has $\|S\|\le1$, $Su_j=g(|u_j|)e_j$ for $j\in A$ and $Su_j=0$
otherwise. With $\mu_j=g(|u_j|)$ we get $\|\mu\|_\D\le1$ and
$\sum_{j\in A}\lambda_j\mu_j=g(|y_A|)=\|y_A\|$.

Since $\|y_A\|\le\|y_{[1,\max A]}\|$, the statements on $T$ follow from Corollary~\ref{c:ideals}(a).
\end{proof}

\begin{example}\label{e:l1linf}
\emph{Integral but not nuclear.} Let $X=\ell_1$, $Y=\ell_\infty$ and
$T=D_\lambda$, $Te_j=\lambda_je_j$. Here $E=\ell_1$ and $F=c_0$. For finitely
supported $\mu$, every $S:\ell_\infty\to\ell_1$ with $Se_j=\mu_je_j$ has
$\|S\|\ge\|S(\sum_{j\in A}\varepsilon_je_j)\|_1=\sum_j|\mu_j|$, and
$Sy=(\mu_jy_j)$ attains this; so $\|\mu\|_\D=\|\mu\|_1$ and
$\|\lambda\|_{\D^\times}=\|\lambda\|_\infty$. By Theorem~\ref{t:max} (which does not use compactness), every
bounded $D_\lambda:\ell_1\to\ell_\infty$ is integral with
$i(D_\lambda)=\|\lambda\|_\infty$. By Corollary~\ref{c:ideals}(a), $D_\lambda$ is
nuclear with $\nu(D_\lambda)=\|\lambda\|_\infty$ if $\lambda\in c_0$;
conversely a nuclear $D_\lambda$ is compact, so $\lambda\in c_0$. Thus the
inclusion $\ell_1\to\ell_\infty$ is an integral, non-nuclear lattice
homomorphism. (For $\lambda=\mathbf 1$ integrality also follows from
$\sum_jx_jy_j=\mathbb E_\varepsilon\langle x,\varepsilon\rangle
\langle y,\varepsilon\rangle$.) The
nuclearity criterion $\lambda\in c_0$ agrees with Tong's characterization of
nuclear diagonal maps $\ell_1\to\ell_\infty$ \cite{Tong}, as quoted
in~\cite[p.~136]{Ga}.
\end{example}

Proposition~\ref{p:l1} contains Example~\ref{e:l1linf} ($Y=\ell_\infty$). For $Y=\ell_q$,
$1\le q<\infty$, it gives $\nu(D_\lambda:\ell_1\to\ell_q)=\|\lambda\|_q$, in
accordance with Tong's theorem.

\begin{example}\label{e:mpsi}
\emph{A compact integral lattice homomorphism that is not nuclear.} Let
$\psi(t)=\log(1+t)$ and let $Y=m_\psi$ be the Marcinkiewicz sequence space,
$\|y\|=\sup_n\psi(n)^{-1}\sum_{k\le n}y^\#_k$. Let $X=\ell_1$ and $Te_j=
j^{-1}e_j$. Then $\|e_j\|_Y=1/\log2$, so $\lambda_j=(j\log 2)^{-1}$ and
$u_j=(\log2)e_j$.
\begin{itemize}[leftmargin=*]
\item $T$ is compact: $\|T-TP_N\|=\sup_{j>N}\|Te_j\|\to0$.
\item $T$ is integral: $\|\sum_{j\le n}j^{-1}e_j\|\le\sup_m
\psi(m)^{-1}\sum_{k\le m}k^{-1}<\infty$.
\item $T$ is not nuclear: for $N\ge2$,
\[
\Bigl\|\sum_{N<j\le N^2}j^{-1}e_j\Bigr\|\ge
\frac{\sum_{N<j\le N^2}j^{-1}}{\psi(N^2-N)}\ge\frac{\log(N-1)}{2\log N},
\]
so $\sum_jj^{-1}e_j$ does not converge in $Y$, and Proposition~\ref{p:l1}
applies.
\end{itemize}
So $T$ is compact and integral but not nuclear. The obstruction is
exactly that $\sum_jj^{-1}e_j$ lies in $m_\psi$ but not in its order
continuous part.
\end{example}

\subsection{Finely divisible $c_0$-sequences; Orlicz and Lorentz targets}\label{s:ri}
A compact integral $T$ need not be nuclear
(Example~\ref{e:mpsi}). We ask for which $Y$ it always is. By
Proposition~\ref{p:l1}, when $E=\ell_1$ this is a question about disjoint
series in $Y$, and it has a lattice-theoretic answer.

\begin{definition}
A \emph{finely divisible $c_0$-sequence} in a Banach lattice $Y$ is a sequence $(w_k)$ of
pairwise disjoint positive elements with $\inf_k\|w_k\|>0$ and
$\sup_n\|\sum_{k\le n}w_k\|<\infty$, such that each $w_k$ is a finite sum of
pairwise disjoint positive elements of norm at most $1/k$.
\end{definition}

A finely divisible $c_0$-sequence spans a sublattice lattice isomorphic to $c_0$: with
$\delta=\inf_k\|w_k\|$ and $C=\sup_n\|\sum_{k\le n}w_k\|$,
\[
\delta\max_k|a_k|\le\Bigl\|\sum_ka_kw_k\Bigr\|\le C\max_k|a_k|.
\]
So KB-spaces contain none. The term is new. Without the splitting condition, $(w_k)$ is a disjoint sequence spanning a lattice copy of $c_0$, and such sequences exist iff $Y$ is not a KB-space \cite[Theorem~2.4.12]{MN}, \cite[Theorems~4.60, 4.61]{AB}. The splitting condition is what distinguishes, e.g., $(\bigoplus_n\ell_1^n)_{c_0}$, which contains finely divisible $c_0$-sequences, from $\ell_\infty$ and $L_\infty$, which contain copies of $c_0$ but no finely divisible $c_0$-sequences (Remark~\ref{r:dust}(a)).

\begin{theorem}\label{t:dust}
Let $X$ be an AL-space such that $X^*$ has infinitely many atoms (e.g.\ $X=\ell_1$), and let
$Y$ be a Banach lattice. Every compact integral disjointness preserving
$T:X\to Y$ is nuclear if and only if $Y$ contains no finely divisible $c_0$-sequence.
\end{theorem}

\begin{proof}
Suppose $(w_k)$ is a finely divisible $c_0$-sequence, $w_k=\sum_{i\le m_k}v_{k,i}$.
Enumerate the $v_{k,i}$ in the order $k=1,2,\dots$, $i=1,\dots,m_k$, and put
$\lambda_j=\|v_{k,i}\|$, $u_j=v_{k,i}/\|v_{k,i}\|$ for the $j$-th element.
Then $\lambda_j\to0$, so $W:\ell_1\to Y$, $We_j=\lambda_ju_j$, is compact,
and $T=WQ$ is compact, where $Qx=(\delta_j(x))_j$ for a sequence of distinct norm-one atoms $\delta_j$ of $X^*$; $\|Q\|\le1$ by Lemma~\ref{l:cj}(b),(d). Every partial sum $\sum_{j\le n}\lambda_ju_j$ lies
between $0$ and some $\sum_{k\le K}w_k$, so the partial sums are bounded and
$T$ is integral by Proposition~\ref{p:l1}. Every tail contains entire blocks
$w_k$, of norm at least $\inf\|w_k\|>0$, so $\sum_j\lambda_ju_j$ does not
converge and $T$ is not nuclear.

Conversely, let $T$ be compact and integral but not nuclear. Then
$W$ is compact (Lemma~\ref{l:genW}), so every subsequence of the disjoint sequence
$We_j=\lambda_ju_j$ has a convergent subsequence, whose limit is $0$ by
Lemma~\ref{l:disj}; hence $\lambda_j\to0$. The partial sums of
$\sum_j\lambda_j|u_j|$ are bounded, and they are not Cauchy. Hence there are
$\delta>0$ and finite sets $A_1<A_2<\cdots$ with
$\|\sum_{j\in A_k}\lambda_j|u_j|\|\ge\delta$; passing to a subsequence we may
assume $\lambda_j\le1/k$ for $j\in A_k$. Then $w_k=\sum_{j\in A_k}
\lambda_j|u_j|$ is a finely divisible $c_0$-sequence: $\sum_{k\le n}w_k\le\sum_{j\le\max
A_n}\lambda_j|u_j|$.
\end{proof}

\begin{remark}\label{r:dust}
(a) Order continuity of $Y$ is neither necessary nor sufficient.
$Y=\ell_\infty$ or $L_\infty$ contains no finely divisible $c_0$-sequence (an element
that is a disjoint sum of pieces of norm $\le1/k$ has norm $\le1/k$), in
accordance with Example~\ref{e:l1linf}. The order continuous lattice
$Y=(\bigoplus_n\ell_1^n)_{c_0}$ contains one, $w_k=\sum_{i\le k}k^{-1}e_{k,i}$.

(b) If $Y$ is a Banach function space with the Fatou property, then for $E=\ell_1$
the conditions become explicit. Put $s=\sum_j\lambda_j|u_j|$ (pointwise) and
$S_N=\bigcup_{j>N}\operatorname{supp}u_j$. Then $T$ is integral iff $s\in Y$,
and then $i(T)=\|s\|_Y$; $T$ is nuclear iff moreover $\|s\chi_{S_N}\|_Y\to0$.
\end{remark}

An order continuous Banach function space $Y$ with the Fatou property is a
KB-space: if $0\le y_n\uparrow$ and $\sup\|y_n\|<\infty$, then
$y=\sup y_n\in Y$ by the Fatou property, and $\|y-y_n\|\to0$ by order
continuity.

\begin{theorem}\label{t:ri}
Let $Y$ be a rearrangement invariant Banach function space with the Fatou
property on $I=[0,1]$ or $I=(0,\infty)$ with Lebesgue measure, whose
fundamental function satisfies $\varphi_Y(0+)=0$. Let $X$ be an AL-space such that $X^*$ has infinitely many atoms (e.g.\ $X=\ell_1$). The following are equivalent:
\begin{enumerate}[label=(\alph*)]
\item $Y$ has order continuous norm;
\item every compact integral disjointness preserving $T:X\to Y$ is nuclear.
\end{enumerate}
\end{theorem}

\begin{proof}
(a)$\Rightarrow$(b): $Y$ is a KB-space, so bounded disjoint positive series
converge; apply Proposition~\ref{p:l1}. 

(b)$\Rightarrow$(a). Suppose $Y$ is not order continuous, and let $Y_a$ be its
order continuous part, a closed ideal \cite[Ch.~1, Theorem~3.8]{BS}. Since
$\varphi_Y(0+)=0$, $Y_a$ coincides with the closure of the simple functions
\cite[Ch.~2, Theorem~5.5]{BS}; in particular every bounded function supported
on a set of finite measure lies in $Y_a$.
Take $0\le x\in Y\setminus Y_a$, $\theta=\operatorname{dist}(x,Y_a)>0$, sets
$F_n\uparrow I$ of finite measure and $x_n=x\chi_{\{x\le n\}\cap F_n}\in Y_a$.
Then $x_n\uparrow x$, $\operatorname{dist}(x-x_n,Y_a)=\theta$, and by the
Fatou property $\|x_m-x_n\|\uparrow\|x-x_n\|\ge\theta$ as $m\to\infty$.
Choose $n_1<n_2<\cdots$ with $\|w_k\|\ge\theta/2$ for
$w_k=x_{n_{k+1}}-x_{n_k}=x\chi_{G_k}$. Then $0\le\sum_{k\le n}w_k\le x$, $x\le
n_{k+1}$ on $G_k$ and $|G_k|<\infty$. Partition $G_k$ into finitely many sets
$S$ with $n_{k+1}\varphi_Y(|S|)\le1/k$; then $\|x\chi_S\|\le1/k$. So $(w_k)$
is a finely divisible $c_0$-sequence, and Theorem~\ref{t:dust} applies.
\end{proof}

\begin{corollary}[Orlicz spaces]\label{c:orlicz}
Let $\Phi$ be an $N$-function, i.e.\ convex, finite, with $\Phi(t)/t\to0$ as $t\to0$ and $\Phi(t)/t\to\infty$ as $t\to\infty$. Let $Y=L_\Phi(\mu)$, where $\mu$ is Lebesgue measure on an interval or the
counting measure on $\N$, and let $X$ be an AL-space such that $X^*$ has infinitely many atoms (e.g.\ $X=\ell_1$). Every compact integral disjointness preserving $T:X\to L_\Phi$ is
nuclear iff $L_\Phi=E_\Phi$, i.e.\ iff $\Phi\in\Delta_2$ for large $u$ (bounded
interval), for all $u$ (unbounded interval), or for small $u$ (counting
measure). Moreover, if $L_\Phi=E_\Phi$ then every
integral operator from any Banach space into $L_\Phi$ is nuclear, with
$\nu=i$.
\end{corollary}

\begin{proof}
For Lebesgue measure this is Theorem~\ref{t:ri}, since
$\varphi_{L_\Phi}(t)=1/\Phi^{-1}(1/t)\to0$. For the counting measure the
argument is the same with $F_n=\{1,\dots,n\}$, $x_n=x\chi_{F_n}$ and single
coordinates as pieces: $x_i\to0$ for $x\in\ell_\Phi$ and
$\|x_ie_i\|=|x_i|/\Phi^{-1}(1)$, so choosing the $n_k$ large enough makes all
pieces in $w_k$ of norm $\le1/k$. If $L_\Phi=E_\Phi$, then $L_\Phi$ is separable
\cite[Ch.~1, Corollary~5.6]{BS}. Since $\Phi$ is an $N$-function, its complementary function $\Psi$ is an $N$-function, and $L_\Phi$ is the dual of $E_\Psi$ (up to an equivalent norm). A separable dual space has the Radon--Nikod\'ym property
\cite[Appendix~D3]{DF}, and the Radon--Nikod\'ym property is invariant under isomorphisms, so
$\mathfrak I(Z,L_\Phi)=\mathfrak N(Z,L_\Phi)$ isometrically for every Banach
space $Z$ \cite[Appendix~D7, Corollary~1]{DF}.
\end{proof}

For example, a compact integral non-nuclear lattice homomorphism
$\ell_1\to L_{\exp}[0,1]$ is obtained from $x(t)=\log(1/t)$ by the
construction above.

\begin{corollary}[Lorentz spaces]\label{c:lorentz}
Let $\phi$ be concave and increasing on $I=[0,1]$ or $(0,\infty)$,
$\phi(0)=0$, and let $\Lambda_\phi$ be the Lorentz space with norm
$\|x\|=\int_Ix^*\,d\phi=\phi(0+)\|x\|_\infty+\int_Ix^*(t)\phi'(t)\,dt$. Let $X$ be an AL-space such that $X^*$ has infinitely many atoms (e.g.\ $X=\ell_1$). Every compact integral
disjointness preserving $T:X\to\Lambda_\phi$ is nuclear, except when
$I=(0,\infty)$, $\phi(0+)=0$ and $\phi(\infty)<\infty$.

Moreover, if $I=(0,\infty)$, $\phi(0+)=0$, $\phi(\infty)=\infty$ and
$\phi(t)/t\to\infty$ as $t\to0$, then every integral operator from any Banach
space into $\Lambda_\phi$ is nuclear, with $\nu=i$.
\end{corollary}

\begin{proof}
$\Lambda_\phi$ is a rearrangement invariant Banach function space (so it has
the Fatou property) with fundamental function $\phi$, and its norm has the
stated form \cite[Ch.~2, Definition~5.12, (5.19), Theorem~5.13]{BS}.

\emph{Order continuity.} On $(0,\infty)$, $\Lambda_\phi$ is separable
(equivalently, order continuous) iff $\phi(0+)=0$ and $\phi(\infty)=\infty$
\cite[Ch.~II, Lemma~5.1]{KPS}. For completeness we indicate the argument,
which also covers $I=[0,1]$. If $\phi(0+)>0$, then $(\Lambda_\phi)_a=\{0\}$
\cite[Ch.~2, Theorem~5.5(b)]{BS}. If $\phi(0+)=0$, $I=(0,\infty)$ and
$\phi(\infty)<\infty$, then $\mathbf 1\in\Lambda_\phi$ and
$\|\chi_{[n,\infty)}\|=\phi(\infty)\not\to0$, so $\Lambda_\phi$ is not order
continuous. In the remaining case ($\phi(0+)=0$, and $I=[0,1]$ or
$\phi(\infty)=\infty$) $\Lambda_\phi$ is order continuous: for
$f\in\Lambda_\phi$ we have $f^*(\infty)=0$ (otherwise
$\|f\|\ge f^*(\infty)\phi(\infty)=\infty$ on $(0,\infty)$), so every set
$\{|f|>s\}$, $s>0$, has finite measure. Hence, if $E_n\downarrow\emptyset$
a.e., then $(f\chi_{E_n})^*\to0$ pointwise on $(0,\infty)$, and
$\|f\chi_{E_n}\|=\int(f\chi_{E_n})^*\phi'\,dt\to0$ by dominated convergence,
with majorant $f^*\phi'$; see \cite[Ch.~1, Definition~3.1]{BS}.

If $\phi(0+)=0$, Theorem~\ref{t:ri} applies. Let $\phi(0+)>0$ and $\phi_0=\phi-\phi(0+)$, so
$\|x\|=\phi(0+)\|x\|_\infty+\|x\|_{\Lambda_{\phi_0}}$. If $(w_k)$ were a finely divisible
$c_0$-sequence, then $\|w_k\|_\infty\le1/(k\phi(0+))\to0$, since $w_k$ is a
disjoint sum of pieces of norm $\le1/k$. If $I=[0,1]$ or
$\phi(\infty)=\infty$, then $\Lambda_{\phi_0}$ is order continuous, hence a KB
space, so the bounded disjoint series $\sum_kw_k$ converges in
$\Lambda_{\phi_0}$ and $\|w_k\|_{\Lambda_{\phi_0}}\to0$. If $I=(0,\infty)$ and
$\phi(\infty)<\infty$, then $\|x\|\le\phi(\infty)\|x\|_\infty$. In both cases
$\|w_k\|\to0$, a contradiction; apply Theorem~\ref{t:dust}.

\emph{The Radon--Nikod\'ym case.} Let $I=(0,\infty)$, $\phi(0+)=0$,
$\phi(\infty)=\infty$ and $\phi(t)/t\to\infty$ as $t\to0$. The associate space of
$\Lambda_\phi$ is the Marcinkiewicz space $M_\phi$ with norm
$\sup_h\phi(h)^{-1}\int_0^hy^*$ \cite[Ch.~II, \S5.2]{KPS}, whose fundamental
function is $t/\phi(t)$. By the Lorentz--Luxemburg theorem
\cite[Ch.~1, Theorem~2.7]{BS}, $\Lambda_\phi=(\Lambda_\phi)''=M_\phi'$. Since
$t/\phi(t)\to0$ as $t\to0$, $((M_\phi)_b)^*=M_\phi'=\Lambda_\phi$
\cite[Ch.~2, Theorem~5.5(a)]{BS}. Thus $\Lambda_\phi$ is a dual space, and it
is separable by \cite[Ch.~II, Lemma~5.1]{KPS}. Hence it has the
Radon--Nikod\'ym property \cite[Appendix~D3]{DF}, and
$\mathfrak I(Z,\Lambda_\phi)=\mathfrak N(Z,\Lambda_\phi)$ isometrically for
every Banach space $Z$ \cite[Appendix~D7, Corollary~1]{DF}.
\end{proof}

The condition $\phi(t)/t\to\infty$ cannot be dropped from this argument:
for $\phi(t)=t$, $\Lambda_\phi=L_1$, which fails the Radon--Nikod\'ym property,
so there are integral operators into $L_1$ that are not nuclear
\cite[Appendix~D7, Proposition~(2)]{DF}. Such operators can be disjointness preserving (e.g.\ the inclusion $C[0,1]\to L_1[0,1]$), but they cannot be compact and disjointness
preserving, by the following simple observation.

\begin{proposition}\label{p:AL}
Let $X$ be a Banach lattice, let $Y$ be an AL-space (e.g.\ $L_1(\eta)$),
and let $T$ be as in \eqref{e:AK}. Then $\|\mu\|_\D=\max_j|\mu_j|$ for
finitely supported $\mu$, so $\D^\times=(\D^\times)_a=\ell_1$. Consequently
$T$ is integral iff it is nuclear iff $\sum_j\lambda_j<\infty$, and then
$i(T)=\nu(T)=\sum_j\lambda_j$. In particular, every compact integral disjointness preserving operator into an AL-space is nuclear.
\end{proposition}

\begin{proof}
If $Su_j=\mu_je_j$, then $\|S\|\ge\|Su_j\|=|\mu_j|$. Conversely, let $e\in
Y^*$ be the functional with $e(y)=\|y\|$ for $y\ge0$, let $P_j^\pm$ be the
band projections of $Y^{**}$ onto the bands generated by $u_j^\pm$, and put
$g_j(y)=e(P_j^+y-P_j^-y)$, as in the proof of Proposition~\ref{p:l1}. Then
$g_i(u_j)=\delta_{ij}\|u_j\|=\delta_{ij}$, and $S=\sum_j\mu_jg_j\otimes e_j$
satisfies $\|Sy\|_E\le\max_j|\mu_j|\sum_j|g_j(y)|\le\max_j|\mu_j|\,e(|y|)=
\max_j|\mu_j|\,\|y\|$. Now apply Corollary~\ref{c:ideals}(a).
\end{proof}

So $L_1$ behaves well for disjointness preserving operators, although it
fails the Radon--Nikod\'ym property.

The exceptional case is genuinely different: for $\phi(t)=\min(t,1)$,
$\Lambda_\phi=L_1+L_\infty$ on $(0,\infty)$ with the norm $\int_0^1x^*$
\cite[Ch.~2, Theorem~6.4]{BS}, and
$w_k=\chi_{[k-1,k)}$, split into intervals of length $1/k$, is a finely divisible
$c_0$-sequence: $\|w_k\|=1$, $\sum_kw_k\le\mathbf 1$, and pieces have norm
$1/k$. So there is a compact integral non-nuclear lattice homomorphism
$\ell_1\to L_1+L_\infty$. Theorem~\ref{t:ri} also covers the Marcinkiewicz spaces $M_\psi$
with $\psi(t)/t\to\infty$ as $t\to0$, e.g.\ weak $L_p$, $1<p<\infty$, which
are not order continuous; Example~\ref{e:mpsi} is the sequence-space analogue.

The hypothesis $\varphi_Y(0+)=0$ in Theorem~\ref{t:ri} is used only to cut
elements into small pieces; when $\varphi_Y(0+)>0$ both answers occur. For
Lorentz spaces with $\phi(0+)>0$ there is no finely divisible $c_0$-sequence
(Corollary~\ref{c:lorentz}). On the other hand, let $Y=L_\infty\cap M_\psi$
on $(0,\infty)$, $\psi(t)=\log(1+t)$, with the norm
$\max(\|x\|_\infty,\|x\|_{M_\psi})$, so $\varphi_Y(0+)=1$. For
$x(t)=1/(1+t)$ we have $\int_0^tx^*=\psi(t)$, and every tail $x\chi_{[a,\infty)}$
has $M_\psi$-norm $1$, since $\log\frac{1+a+t}{1+a}/\log(1+t)\to1$. A piece
$x\chi_{[b,2b)}$ has norm at most
$\max\bigl(\frac1{1+b},\frac{b}{(1+b)\log(1+b)}\bigr)\to0$. Cutting
$[a_k,a_{k+1})$ into such dyadic pieces, with $a_k\to\infty$ fast, gives a
finely divisible $c_0$-sequence below $x$.

\section{Weighted composition operators $L^p\to L^q$}\label{s:LpLq}
Let $(\Omega,\Sigma,\mu)$ be $\sigma$-finite, $\Omega=\bigcup_nA_n\cup B$ with pairwise disjoint atoms $A_n$ and non-atomic $B$. Let $X=L^p(\mu)$, $Y=L^q(\mu)$, $1\le p,q<\infty$, and let $T=uC_\varphi$, $Tf=u\cdot(f\circ\varphi)$, be bounded, with $S(u)=\{u\ne0\}$. The atoms of $X^*$ are $\delta_n=\mu(A_n)^{-1/p'}\int_{A_n}\cdot\,d\mu$, with $a_n=\chi_{A_n}/\mu(A_n)^{1/p}$, so $E=\ell_p$; and $F=\ell_q$. Also $\M(\ell_q,\ell_p)=\ell_\infty$ if $q\le p$, and $\M(\ell_q,\ell_p)=\ell_s$ with $1/s=1/p-1/q$ if $p<q$. Since $\kappa=1$, Corollary~\ref{c:main} gives:

\begin{corollary}\label{c:LpLq}
$uC_\varphi:L^p\to L^q$ is nuclear iff $\mu(\varphi^{-1}(B)\cap S(u))=0$ and $(\lambda_n)\in\ell_r$, where
\[
\lambda_n=\|Ta_n\|_q=\mu(A_n)^{-1/p}\,\bigl\|u\cdot(\chi_{A_n}\circ\varphi)\bigr\|_q,\qquad
r=1\ (q\le p),\qquad \frac1r=1-\frac1p+\frac1q\ (p<q).
\]
Then $\nu(uC_\varphi)=\|\lambda\|_r$.
\end{corollary}

\begin{proof}
If $\mu(\varphi^{-1}(B)\cap S(u))>0$, then $T$ is not compact: its restriction to $L^p(B)$ is a nonzero disjointness preserving operator on an atomless order continuous lattice, and every compact such operator vanishes, by \eqref{e:AK} and Lemma~\ref{l:cj}(d). Otherwise $T=\sum_n\lambda_n\delta_n\otimes u_n$, $\D=\M(\ell_q,\ell_p)$ isometrically, and $\M^\times=\ell_1$, resp.\ $\ell_{s'}$ with $1/s'=1-1/p+1/q$. Apply Corollary~\ref{c:main}.
\end{proof}

Since $\kappa=1$ and $\ell_r$ ($r<\infty$) is
order continuous, Corollary~\ref{c:ideals}(a) shows that a compact $uC_\varphi:L^p\to
L^q$ is integral iff it is nuclear, with $i=\nu$. For $p>1$ compactness is automatic: an integral operator is completely continuous, hence compact on the reflexive space $L^p$. By
Corollary~\ref{c:ideals}(c), a compact $uC_\varphi$ is $s$-summing iff
$D_\lambda:\ell_p\to\ell_q$ is, with the same norm. Garling
\cite[Theorem~9]{Ga} decides exactly when a diagonal map from $\ell^{p_0'}$
into $\ell^{q}$ is $s$-summing ($0<s<\infty$); here $p_0=p'$. For
instance, if $p'\le s\le q$, then $uC_\varphi$ is $s$-summing iff
$\lambda\in\ell_s$ \cite[Theorem~4(iii)]{Ga}, and for $p=q=2$ it is
$s$-summing for some (equivalently all) $s$ iff $\lambda\in\ell_2$, with
$\pi_2(uC_\varphi)=\|\lambda\|_2$. Since $\kappa=1$, \eqref{e:MD} gives
$\D_{\Pi_{r'}}=\M_{\Pi_{r'}}$, so by Corollary~\ref{c:ideals}(b) the
$r$-integral and $r$-nuclear weighted composition operators $L^p\to L^q$
correspond to the $r$-integral and $r$-nuclear diagonal maps $\ell_p\to\ell_q$,
described in \cite[Theorem~10]{Ga} (with the exceptions listed there).

\begin{remark}\label{r:AES}
In the notation of Corollary~\ref{c:LpLq}, the summability conditions in
Theorems~2.2, 2.5 and~2.8 of \cite{AES} all read
$\sum_n\lambda_n<\infty$. For $q\le p$ this agrees with
Corollary~\ref{c:LpLq}. The necessity parts of the proofs in \cite{AES}
use the identity $\|g\|_{p'}=\sum_n\|g\chi_{A_n}\|_{p'}$ for the densities
in the Pietsch factorization, which fails for $p'>1$; so for $q\le p$ the
corollary also supplies a proof. For $p<q$ the condition is not necessary.
Let $\mu$ be the measure on $\mathbb N$ with $\mu(\{n\})=n^2$, and let
$T:L^1(\mu)\to L^2(\mu)$ be the identity map, i.e.\ $u\equiv1$ and
$\varphi=\mathrm{id}$. Then $\lambda_n=1/n$, so $T$ is nuclear by
Corollary~\ref{c:LpLq} (with $r=2$), while $\sum_n\lambda_n=\infty$. Since $T$
is both a multiplication and a composition operator, this contradicts
Theorem~2.8, Corollaries~2.9 and~2.10, and the first assertion of Remark~2.11
of \cite{AES}. Under the isometries $L^1(\mu)\cong\ell_1$, $L^2(\mu)\cong\ell_2$,
$T$ becomes the diagonal map $D_\lambda:\ell_1\to\ell_2$, $\lambda_n=1/n$, in
accordance with Tong's theorem \cite{Tong}.
\end{remark}

\section{Spectrum and trace}\label{s:spec}
In this section $X=Y$, and $T:X\to X$ is a compact disjointness preserving operator as in
\eqref{e:AK}, with $X$ an arbitrary Banach lattice and $J=\N$ (or finite). We
generalize Kamowitz's description of the spectrum \cite[Theorem~A(2)]{Ka}, determine the algebraic
multiplicities, and study the trace.

\subsection{The index map}
\begin{lemma}\label{l:sigma}
For every $i$ there is at most one $j$ with $\delta_i(u_j)\ne0$.
\end{lemma}

\begin{proof}
$\delta_i$ is a real lattice homomorphism, so $|\delta_i(u_j)|=\delta_i(|u_j|)$ and
$\delta_i(|u_j|)\wedge\delta_i(|u_{j'}|)=\delta_i(|u_j|\wedge|u_{j'}|)=0$ for $j\ne j'$.
\end{proof}

Write $\theta(i)=j$ if $\delta_i(u_j)\ne0$; $\theta$ is a partial map of $J$ into itself. Put
\[
m_i=\delta_i(u_{\theta(i)}),\qquad w_i=\lambda_im_i\qquad(i\in\operatorname{dom}\theta),
\]
so $0<|m_i|\le1$ and $0<|w_i|\le\lambda_i$. Then
\[
Tu_j=\sum_{i:\,\theta(i)=j}w_i\,u_i,\qquad T^*\delta_i=\lambda_{\theta(i)}m_i\,\delta_{\theta(i)}
\quad(i\in\operatorname{dom}\theta),
\]
and $T^*\delta_i=0$ if $i\notin\operatorname{dom}\theta$. A \emph{cycle} of $\theta$ is a set
$C=\{c,\theta(c),\dots,\theta^{p-1}(c)\}$ of $p=|C|$ distinct points with
$\theta^p(c)=c$. Its weight is
\[
w(C)=\prod_{i\in C}w_i\ne0 .
\]
For $X=C(K)$ and $T=uC_\varphi$ as in \eqref{e:wco}, $\theta(i)=j$ iff
$\varphi(k_i)=k_j$ and $u(k_i)\ne0$, and $w_i=u(k_i)\lambda_i/\lambda_{\theta(i)}$.
So the cycles of $\theta$ are the periodic orbits of $\varphi$ in
$\operatorname{coz}u$, and $w(C)=\prod_{c\in C}u(k_c)$.

\subsection{The spectrum}
\begin{lemma}\label{l:det}
Let $B$ be an $N\times N$ matrix with at most one nonzero entry in each row, at
position $(i,\theta(i))$. Then
\[
\det(zI-B)=z^{\,N-\sum_C|C|}\prod_C\bigl(z^{|C|}-w(C)\bigr),
\]
where $C$ runs over the cycles of $\theta$ and $w(C)=\prod_{i\in C}B_{i\theta(i)}$.
\end{lemma}

\begin{proof}
In the expansion $\det(zI-B)=\sum_\pi\operatorname{sgn}\pi\prod_i(zI-B)_{i\pi(i)}$, a
permutation $\pi$ contributes only if $\pi(i)\in\{i,\theta(i)\}$ for all $i$. A cycle of
$\pi$ of length $\ge2$ then follows $\theta$ at every step, so it is a cycle of $\theta$.
Hence each $\theta$-cycle $C$ is either fixed pointwise by $\pi$ or is a cycle of $\pi$, and all
other points are fixed by $\pi$. A fixed point $i$ of $\pi$ contributes $z-B_{ii}$. Here
$B_{ii}\ne0$ only if $\{i\}$ is a cycle of $\theta$. A $\theta$-cycle of length
$p$ used by $\pi$ contributes $(-1)^{p-1}(-1)^pw(C)=-w(C)$. Summing over the
$2^{\#\text{cycles}}$ choices gives the formula.
\end{proof}

\begin{theorem}\label{t:spec}
Let $T$ be a compact disjointness preserving operator on a Banach lattice $X$. Then
the nonzero eigenvalues of $T$, counted with algebraic multiplicity, are the roots
of the equations
\[
\mu^{|C|}=w(C),
\]
where $C$ runs over the cycles of $\theta$. That is, the algebraic multiplicity of $\mu\ne0$ equals the
number of cycles $C$ with $\mu^{|C|}=w(C)$. In particular
$\sigma(T)\setminus\{0\}=\{\mu:\mu^{|C|}=w(C)$ for some cycle $C\}$.
\end{theorem}

\begin{proof}
Let $T_N=\sum_{j\le N}\lambda_j\delta_j\otimes u_j$, so that $T_N\to T$ in operator norm. The range of $T_N$ lies in
$U_N=\operatorname{span}\{u_1,\dots,u_N\}$, which has dimension $N$ because the $u_j$ are disjoint and nonzero. So
the nonzero eigenvalues of $T_N$, with algebraic multiplicities, are those of the matrix
$B_{ij}=\lambda_i\delta_i(u_j)$, $i,j\le N$, of $T_N|_{U_N}$. By
Lemma~\ref{l:sigma} this matrix has at most one nonzero entry per row, at $(i,\theta(i))$ when
$\theta(i)\le N$. Its cycles are exactly the cycles of $\theta$ contained in
$\{1,\dots,N\}$. By Lemma~\ref{l:det}, the nonzero eigenvalues of $T_N$ are the roots of
$\mu^{|C|}=w(C)$ for these cycles. Each root of a single equation is simple, since $w(C)\ne0$.

Let $\Lambda$ be the set of all roots of $\mu^{|C|}=w(C)$, over all cycles $C$ of $\theta$. Every
nonzero eigenvalue of every $T_N$ lies in $\Lambda$.

Let $\mu\ne0$ and choose a circle $\Gamma$ around $\mu$ that contains no point of
$\sigma(T)\cup\Lambda$ other than $\mu$ inside or on it. This is possible because $\Lambda$ has no accumulation point other than $0$. Indeed, a cycle $C$ with
$|w(C)|^{1/|C|}\ge\varepsilon$ contains an index $i$ with $\lambda_i\ge|w_i|\ge\varepsilon$,
since $|w(C)|=\prod_{i\in C}|w_i|$. There are finitely many such indices, and distinct cycles are
disjoint. So only finitely many cycles produce roots of modulus $\ge\varepsilon$.

For large $N$, $\Gamma$ lies in the resolvent set of $T_N$, and the Riesz projections satisfy
$P_N\to P$ in norm. Hence $\operatorname{rank}P_N=\operatorname{rank}P$ for large $N$. Now
$\operatorname{rank}P$ is the algebraic multiplicity of $\mu$ for $T$ (it is $0$ if $\mu\notin\sigma(T)$),
and $\operatorname{rank}P_N$ is the number of cycles $C\subseteq\{1,\dots,N\}$
with $\mu^{|C|}=w(C)$. These numbers increase with $N$ to the total number of such cycles.
\end{proof}

For $X=C(K)$ this is \cite[Theorem~A(2)]{Ka}, now with multiplicities: the
algebraic multiplicity of $\mu\ne0$ for a compact $uC_\varphi$ is the number of periodic
orbits $\{c,\dots,\varphi^{p-1}(c)\}$ of $\varphi$ in $\operatorname{coz}u$ with
$\mu^p=u(c)u(\varphi(c))\cdots u(\varphi^{p-1}(c))$. For compact lattice homomorphisms $T$ whose adjoint $T'$ is also disjointness preserving, a complete description of the spectrum was obtained by Wickstead \cite[Corollary~4]{W2}. Theorem~\ref{t:spec} requires neither positivity of $T$ nor any condition on $T'$, and it also determines the algebraic multiplicities.

\subsection{The trace}
For a finite union $A$ of cycles, let $R_A$ be the operator on $E_A$ that permutes the
unit vectors backwards along the cycles: $(R_Aa)_j=a_{\tau(j)}$, where $\tau(j)$ is the
predecessor of $j$ on its cycle. Put
\[
\rho(T)=\sup_A\|R_A:E_A\to E_A\|\in[1,\infty].
\]
If $E$ is symmetric with symmetric constant $1$, then $\rho(T)=1$. This holds for
$X=C(K)$ or any AM-space ($E=c_0$), for $X=L_p(\mu)$ ($E=\ell_p$), and for AL-spaces
($E=\ell_1$).

\begin{theorem}\label{t:trace}
Let $T$ be a compact disjointness preserving operator on a Banach lattice $X$, and let
$(\mu_k)$ be its nonzero eigenvalues, counted with algebraic multiplicity.
\begin{enumerate}[label=(\alph*)]
\item If $T$ is integral, then $\sum_{\theta(j)=j}|w_j|\le i(T)$, and
$\sum_k|\mu_k|\le\rho(T)\,i(T)$.
\item Suppose that $X$ has the approximation property and $T$ is nuclear. Then
\[
\tr T=\sum_{\theta(j)=j}w_j=\sum_C\ \sum_{\mu^{|C|}=w(C)}\mu ,
\]
where the first sum converges absolutely and the inner sums vanish for
$|C|\ge2$. Thus the trace equals the sum of the eigenvalues, summed cycle by cycle. If
$\rho(T)<\infty$, then $(\mu_k)\in\ell_1$ and $\tr T=\sum_k\mu_k$.
\end{enumerate}
\end{theorem}

\begin{proof}
(a) By Theorem~\ref{t:gen}, $i(T)=\|\lambda\|_{\D^\times}$ with $\D=\D(X;F,E)$. Let $A$ be a finite
union of cycles, and let $Q_A:X\to E_A$, $Q_Ax=(\delta_j(x))_{j\in A}$. By Lemma~\ref{l:cj}(b),
$\|Q_A\|\le1$. Apply Lemma~\ref{l:avg} (with $\mathfrak B=L$) to $S=R_AQ_A$. It gives
$\bar S:X\to E_A$ with $\|\bar S\|\le\|R_A\|$ and
\[
\bar Su_j=(R_AQ_Au_j)_j\,e_j=\delta_{\tau(j)}(u_j)\,e_j=m_{\tau(j)}e_j\quad(j\in A),
\qquad\bar Su_j=0\quad(j\notin A).
\]
Hence $\|\lambda\|_{\D^\times}\ge\|R_A\|^{-1}\sum_{j\in A}\lambda_j|m_{\tau(j)}|$. On a
cycle $C$, $\prod_{j\in C}\lambda_j|m_{\tau(j)}|=|w(C)|$. By the arithmetic--geometric mean
inequality,
\[
\sum_{j\in C}\lambda_j|m_{\tau(j)}|\ge|C|\,|w(C)|^{1/|C|}=\sum_{\mu^{|C|}=w(C)}|\mu| .
\]
With Theorem~\ref{t:spec} this gives $\sum_k|\mu_k|\le\rho(T)\,i(T)$. If $A$ consists
of fixed points only, then $R_A=I$, and we get $\sum_{\theta(j)=j}|w_j|\le i(T)$.

(b) Since $X$ has the approximation property, $(E,X)$ satisfies \textup{(N2)}, so $\lambda\in(\D^\times)_a$ by Theorem~\ref{t:gen}(c). By Theorem~\ref{t:gen}(b), $T_N\to T$ in nuclear norm. The trace is continuous on
$\mathfrak N(X)$ because $X$ has the approximation property, so $\tr T=\lim_N\tr T_N=\lim_N
\sum_{j\le N}\lambda_j\delta_j(u_j)$. Now $\delta_j(u_j)\ne0$ iff $\theta(j)=j$, and then
$\lambda_j\delta_j(u_j)=w_j$. The series converges absolutely by (a). Finally, $\sum_{\mu^p=w}\mu=0$
for $p\ge2$, and for $p=1$ the single root is $w_j$.
\end{proof}

\begin{example}\label{e:nolid}
\emph{The eigenvalues need not be absolutely summable.} The classical example of Kaiser and
Retherford \cite[3.8.2]{PE}, \cite{KR} is a disjointness preserving operator. On the Banach lattice
$\ell_1\oplus\ell_\infty$ it is given by
$T(x,y)=(D_sy,D_tx)$, with $s\in\ell_1$ and $t\in c_0$, $s_nt_n=\lambda_n^2$. It is nuclear, and
its eigenvalues are exactly $\pm\lambda_n$, for an arbitrary prescribed
sequence $(\lambda_n)\in\ell_2$ of nonzero real numbers (take, e.g., $t_n=(\sum_{k\ge n}\lambda_k^2)^{1/2}$ and $s_n=\lambda_n^2/t_n$, as in the proof of Theorem~\ref{t:pq}). In our terms, its cycles are $\{e_n,f_n\}$, with weights
$s_nt_n$. So even within the class of disjointness preserving operators, Grothendieck's
$\ell_2$ cannot be improved in general. Here is a finite-dimensional version, which also shows the
role of $\rho$. Let $X_n=\ell_1^n\oplus_\infty
\ell_\infty^n$, with unit vectors $e_k$ in the first summand and $f_k$ in the second, and let
\[
T_ne_k=f_k,\qquad T_nf_k=\tfrac1ne_k\qquad(k\le n).
\]
$T_n$ is disjointness preserving, with $n$ cycles $\{e_k,f_k\}$ of length $2$ and
weight $1/n$. So it has the eigenvalues $\pm n^{-1/2}$, each of multiplicity $n$, and
$\sum|\mu|=2\sqrt n$. On the other hand, $T_n=U_n+V_n$, where:
\begin{itemize}
\item $U_n:\ell_1^n\to\ell_\infty^n$ is the formal identity, equal to
$\mathbb E_\varepsilon\,\varepsilon\otimes\varepsilon$, so $\nu(U_n)\le1$;
\item $V_n=\frac1n\,\mathrm{id}:\ell_\infty^n\to\ell_1^n$, with $\nu(V_n)\le1$.
\end{itemize}
Hence $\nu(T_n)\le2$. On $X=(\bigoplus_nX_{n})_{c_0}$, which has the approximation property, let
$T=\bigoplus_mm^{-2}T_{m^6}$. Then $T$ is a nuclear disjointness preserving operator with
$\nu(T)\le2\sum m^{-2}$, while $\sum_k|\mu_k|=\sum_m2m^{-2}m^3=\infty$. Here
$\tr T=0$, and each cycle contributes a pair $\pm m^{-5}$ summing to $0$,
in accordance with Theorem~\ref{t:trace}(b). Also $\rho(T)=\infty$: $R_A$ exchanges $e_k$ and
$f_k$, and on $X_n$ this has norm $n$.
\end{example}

\begin{remark}
For nuclear operators on an arbitrary Banach space, the eigenvalue sequence is in
$\ell_2$, and $\ell_2$ is optimal (Grothendieck; \cite[3.8.1, 3.8.2]{PE}). The
trace formula $\tr T=\sum_n\lambda_n(T)$ holds on the ideal $\mathfrak N_{1,2}$ of
$(1,2)$-nuclear operators \cite[4.7.15]{PE}. This ideal contains the operators that are nuclear of
order $2/3$ in Grothendieck's sense, $T=\sum a_i\otimes y_i$ with
$\sum\|a_i\|^{2/3}\|y_i\|^{2/3}<\infty$ \cite[1.7.1, 1.7.13]{PE}, so for these the formula is
Grothendieck's theorem \cite[7.6.2]{PE}. For merely nuclear operators on a Banach space there is no such
general result: the eigenvalues need not even be absolutely summable.
Theorem~\ref{t:trace} shows that for nuclear disjointness preserving operators on Banach lattices with the approximation property the trace formula
always holds in the cycle-wise sense, and fixed points are always absolutely
summable. Absolute summability of all eigenvalues follows from the single
condition $\rho(T)<\infty$, where $\rho(T)$ depends only on $E$ and the cycle structure of $T$, not on its weights. By
Example~\ref{e:nolid}, without this condition absolute summability can fail. The condition is sufficient but not necessary: the Kaiser--Retherford operator of Example~\ref{e:nolid} with $s=t=\lambda$, $\lambda\in\ell_1$, $\lambda_n>0$, has $\rho(T)=\infty$ and the absolutely summable eigenvalues $\pm\lambda_n$. For weighted composition operators on
$C(K)$, $\rho=1$, so $\sum|\mu_k|\le\nu(T)=\sum_j\lambda_j$ and $\tr T=\sum_k\mu_k$.
\end{remark}

\subsection{Eigenvalues when $\rho(T)=\infty$: finite sums of $\ell_p$-spaces}
The constant $\rho$ can be infinite when infinitely many cycles move between parts of $E$ with
different geometry, as in Example~\ref{e:nolid}. (A single such cycle does not suffice: for $X=\ell_1\oplus_\infty c_0$ and $T(x,y)=(y_1e_1,x_1e_1)$ we have $\rho(T)=1$.) The Kaiser--Retherford operator ($E=\ell_1\oplus c_0$) shows that
Grothendieck's $\ell_2$ can then be attained. The next theorem shows that the
eigenvalue exponent interpolates exactly between Theorem~\ref{t:trace} and
Grothendieck's theorem. For $m=2$ and cyclic diagonal operators $(x,y)\mapsto(D_\beta y,D_\alpha x)$ on $\ell_q\oplus\ell_p$, both the exponent and its optimality are due to Kaiser and Retherford \cite[Theorem~3]{KR}; they also computed the eigenvalues of cyclic diagonal operators on finite direct sums \cite[Theorem~1]{KR}, a special case of Theorem~\ref{t:spec}. Theorem~\ref{t:pq} applies to arbitrary cycle structures, to integral operators, and to lattices $E$ that are only isomorphic to such sums.

\begin{theorem}\label{t:pq}
Let $1\le p_1\le p_2\le\dots\le p_m\le\infty$, and suppose that $J=J_1\cup\dots\cup J_m$ (disjointly) with
\[
K^{-1}\|a\|_{\mathbf p}\le\|a\|_E\le K\|a\|_{\mathbf p},\qquad
\|a\|_{\mathbf p}:=\max_{1\le r\le m}\|a|_{J_r}\|_{p_r}
\]
(with $c_0$ in place of $\ell_\infty$ if $p_r=\infty$). Define $c\in[1,2]$ by
\[
\frac1c=1-\frac12\Bigl(\frac1{p_1}-\frac1{p_m}\Bigr).
\]
Then the nonzero eigenvalues $(\mu_k)$ of every compact integral (in particular every
nuclear) disjointness preserving $T:X\to X$, counted with algebraic multiplicity, satisfy
\[
\|(\mu_k)\|_c\le mK^2\,i(T).
\]
The exponent $c$ is optimal if $J_1$ and $J_m$ are infinite: for every sequence $(\mu_n)\in\ell_c$ of nonzero real numbers, $(\pm\mu_n)$ is the eigenvalue sequence of a nuclear disjointness preserving operator on
$\ell_{p_1}\oplus\ell_{p_m}$ ($\ell_{p_1}\oplus c_0$ if $p_m=\infty$). For $m=2$, $p_1=1$, $p_2=\infty$ this is the Kaiser--Retherford example.
\end{theorem}

\begin{proof}
Put $\beta=\frac12(1/p_1-1/p_m)=1-1/c\in[0,1/2]$. Let $A$ be a finite union of
cycles, and let $r(j)$ be the index with $j\in J_{r(j)}$. Put $b_j=1/p_{r(j)}$ and $d_j=(b_j-b_{\tau(j)})^+$. On each cycle $C$, $\sum_{j\in C}(b_j-b_{\tau(j)})=0$, hence
\begin{equation}\label{e:pq0}
\sum_{j\in C}d_j=\frac12\sum_{j\in C}|b_j-b_{\tau(j)}|\le\frac{|C|}2\Bigl(\frac1{p_1}-\frac1{p_m}\Bigr)=|C|\,\beta .
\end{equation}
Choose $h_C>0$ with $\sum_{C\subseteq A}h_C\le1$, put $\gamma_j=(h_C/|C|)^{d_j}$ for $j\in C$, and let $R_\gamma=D_\gamma R_A$, so $(R_\gamma a)_j=\gamma_ja_{\tau(j)}$.

Let $P_r$ be the coordinate projection onto $A\cap J_r$, and consider the pieces $P_rR_\gamma P_s$ from $\ell_{p_s}(A\cap J_s)$ to $\ell_{p_r}(A\cap J_r)$. Since $\tau$ is injective, each piece is a weighted injection of coordinates with weights $\gamma_j\le1$. If $p_s\le p_r$, its norm is at most $1$. If $p_r<p_s$, put $1/t=1/p_r-1/p_s$. For the corresponding indices $j$ we have $d_j=1/t$, so $\gamma_j^t=h_C/|C|$ and $\sum_j\gamma_j^t\le\sum_C|C|\,h_C/|C|\le1$; by H\"older's inequality the norm is again at most $1$. For fixed $r$ the pieces $P_rR_\gamma P_s$, $s=1,\dots,m$, have disjoint supports, so $\|R_\gamma a\|_{\mathbf p}\le m\|a\|_{\mathbf p}$, and $\|R_\gamma:E_A\to E_A\|\le mK^2$.

As in the proof of Theorem~\ref{t:trace}, apply Lemma~\ref{l:avg} to $R_\gamma Q_A$ and use
Theorem~\ref{t:gen}. Then the arithmetic--geometric mean inequality on each cycle gives
\begin{equation}\label{e:pq1}
\sum_{C\subseteq A}|C|\,|\mu_C|\,\Gamma(C)^{1/|C|}\le\sum_{j\in A}\lambda_j\gamma_j
|m_{\tau(j)}|\le mK^2\,i(T),
\end{equation}
where $|\mu_C|=|w(C)|^{1/|C|}$ is the common modulus of the $|C|$ eigenvalues
coming from $C$ (Theorem~\ref{t:spec}), and $\Gamma(C)=\prod_{j\in C}\gamma_j$. By \eqref{e:pq0}, since $h_C/|C|\le1$,
\[
\Gamma(C)^{1/|C|}=\Bigl(\frac{h_C}{|C|}\Bigr)^{\frac1{|C|}\sum_{j\in C}d_j}\ge\Bigl(\frac{h_C}{|C|}\Bigr)^{\beta}.
\]
So \eqref{e:pq1} gives
$\sum_{C\subseteq A}|C|^{1-\beta}|\mu_C|\,h_C^{\beta}\le mK^2i(T)$ for all such $(h_C)$. If
$\beta>0$, taking the supremum over $(h_C)$ (H\"older duality between $\ell_{1/\beta}$ and
$\ell_{1/(1-\beta)}$) yields
\[
\Bigl(\sum_{C\subseteq A}|C|\,|\mu_C|^c\Bigr)^{1/c}
=\Bigl\|\bigl(|C|^{1-\beta}|\mu_C|\bigr)_C\Bigr\|_{1/(1-\beta)}\le mK^2\,i(T).
\]
If $\beta=0$, this is \eqref{e:pq1} with $\gamma\equiv1$. Letting $A$ increase gives the
estimate.

\emph{Optimality.} This is the construction of \cite[Theorem~3(b)]{KR}. Extending by zero, it suffices to treat $m=2$, $p=p_1$, $q=p_m$. Let $q<\infty$, $X=\ell_p\oplus\ell_q$, and
$T(x,y)=(D_s y,D_tx)$, with $D_s:\ell_q\to\ell_p$ and $D_t:\ell_p\to\ell_q$. By Corollary~\ref{c:LpLq} (with $\mu$ counting measure), $\nu(D_s)=\|s\|_1$ and $\nu(D_t)=\|t\|_a$ with
$1/a=1-1/p+1/q$. The cycles are $\{e_n,f_n\}$, so the eigenvalues are $\pm(s_nt_n)^{1/2}$.
Let $(\mu_n)\in\ell_c$ be real and nonzero. Since $q<\infty$, we have $c<2$, and $2/c=1+1/a$, i.e.\ $(2-c)a=c$. Put $s_n=|\mu_n|^c$ and $t_n=|\mu_n|^{2-c}$. Then $s\in\ell_1$, $t\in\ell_a$ and $s_nt_n=\mu_n^2$, so $T$ is nuclear with eigenvalues
$\pm\mu_n$.

For $q=\infty$ take $X=\ell_p\oplus c_0$, $D_s:c_0\to\ell_p$ and $D_t:\ell_p\to c_0$. By Corollary~\ref{c:AM}, $\nu(D_s)=\|s\|_1$. By Corollary~\ref{c:main} ($\kappa=1$ in $c_0$, and $c_0$ is order continuous), $\nu(D_t)=\|t\|_{p'}$ for $p>1$, and $D_t$ is nuclear iff $t\in c_0$ for $p=1$. If $p>1$, then $c<2$ and $2/c=1+1/p'$, and the factorization $s_n=|\mu_n|^c$, $t_n=|\mu_n|^{2-c}$ applies with $a=p'$. If $p=1$, then $c=2$ and $(\mu_n^2)\in\ell_1$. Put $r_n=\sum_{k\ge n}\mu_k^2>0$, $t_n=r_n^{1/2}$ and $s_n=\mu_n^2/t_n$. Then $t\in c_0$, $s_nt_n=\mu_n^2$, and $s\in\ell_1$, since $s_n=(r_n-r_{n+1})/\sqrt{r_n}\le2(\sqrt{r_n}-\sqrt{r_{n+1}})$, so $\sum_ns_n\le2\sqrt{r_1}$.
\end{proof}

\begin{remark}
Special cases:
\begin{itemize}
\item $p_1=p_m$: $c=1$, which recovers Theorem~\ref{t:trace} for $E\simeq\ell_p$.
\item $p_1=1$, $p_m=\infty$: $c=2$, Grothendieck's bound, attained by Kaiser--Retherford.
\item The exponent depends only on the extreme exponents $p_1$ and $p_m$; the intermediate summands affect only the constant.
\item $X=L_p(\mu)\oplus L_q(\eta)$, $p\le q$. The lattice $E$ is generated only by the coordinate functionals of the atoms $\delta_j$ occurring in \eqref{e:AK}, so $E=\ell_p(J_1)\oplus\ell_q(J_2)$, where $J_1$, $J_2$ depend on $T$ and may be finite. Theorem~\ref{t:pq} still applies, so the eigenvalues of every nuclear disjointness preserving operator on $X$ lie in $\ell_c$, $1/c=1-\frac12(1/p-1/q)$. If $\mu$ and $\eta$ both have infinitely many atoms, the exponent $c$ is optimal for operators on $X$.
\item $X=C(\Omega)\oplus L_p(\eta)$: in the same way $E=\ell_p(J_1)\oplus c_0(J_2)$, and the eigenvalues lie in $\ell_c$ with $1/c=1-1/(2p)$; this is optimal if $\Omega$ is infinite and $\eta$ has infinitely many atoms.
\end{itemize}
For comparison, Pisier's bound for $\theta$-Hilbertian spaces \cite[3.8.3, Remark]{PE},
applied to $\ell_p\oplus\ell_q$ with $2\le p\le q$ ($\theta=2/q$), gives $\ell_r$ with
$1/r=\frac12+\frac1q$ for all nuclear operators. This is weaker than $\ell_c$ for disjointness
preserving ones; e.g.\ $p=2$, $q=4$ gives $r=4/3$ versus $c=8/7$.
\end{remark}

\begin{remark}\label{r:m}
The constant $m$ in Theorem~\ref{t:pq} is optimal, even if $p_1=\dots=p_m$ and $K=1$.
Let $Z_m=(\bigoplus_{r=1}^m\ell_1^m)_{\ell_\infty}$ with unit vectors $e_{r,s}$,
$\|x\|=\max_r\sum_s|x_{r,s}|$, and let $(T_mx)_{r,s}=x_{s,r}$. Then $T_m$ is a lattice
isomorphism and, by Lemma~\ref{l:cj}(d), $E$ is lattice isometric to $Z_m$, with $J_r=\{(r,s):1\le s\le m\}$, $p_r=1$, $K=1$ and $c=1$. For
$\varepsilon\in\{-1,1\}^m$ put $f_{r,\varepsilon}(x)=\sum_s\varepsilon_sx_{r,s}$ and
$y_{r,\varepsilon}=\sum_s\varepsilon_se_{s,r}$. Then
$\|f_{r,\varepsilon}\|=\|y_{r,\varepsilon}\|=1$ and
$T_m=2^{-m}\sum_{r=1}^m\sum_\varepsilon f_{r,\varepsilon}\otimes y_{r,\varepsilon}$, so
$\nu(T_m)\le m$. On the other hand, $x=\sum_re_{r,1}$ has norm $1$ and
$\|T_mx\|=\|\sum_re_{1,r}\|=m$. Hence $i(T_m)=\nu(T_m)=\|T_m\|=m$. Since $T_m^2=I$, the
eigenvalues are $\pm1$ with multiplicities $m(m+1)/2$ and $m(m-1)/2$, so
$\sum_k|\mu_k|=m^2=m\,i(T_m)$.

The finiteness of $m$ is essential. In $X=(\bigoplus_{r\ge1}\ell_1)_{c_0}$ the closed linear
span of $\{e_{1,j}\}_{j\ge1}\cup\{e_{r,1}\}_{r\ge2}$ is a band lattice isometric to
$\ell_1\oplus_\infty c_0$, which carries the Kaiser--Retherford operator. We extend this operator to $X$ by setting it equal to zero on the disjoint complement of this band; the extension is a nuclear disjointness preserving operator on $X$ with the same nonzero eigenvalues. So, although every
block of $X$ is $\ell_1$, the eigenvalues of nuclear disjointness preserving operators on $X$
lie in $\ell_2$ but not, in general, in any $\ell_c$ with $c<2$.
\end{remark}

\begin{remark}\label{r:c2}
For every Banach lattice $X$ (indeed every Banach space) and every integral $T:X\to X$, the nonzero eigenvalues satisfy $\|(\mu_k)\|_2\le C\,i(T)$ with an absolute constant $C$. Indeed, an integral operator is $2$-summing with $\pi_2(T)\le\pi_1(T)\le i(T)$, and the eigenvalues of a $2$-summing operator on a complex Banach space satisfy $(\sum_k|\mu_k|^2)^{1/2}\le\pi_2(T)$ \cite{JKMR}; passing to the complexification costs only an absolute constant. In particular, if $p_1=1$ and $p_m=\infty$, then $c=2$, and the estimate of Theorem~\ref{t:pq} holds with a constant independent of $m$ and $K$.
\end{remark}

If $E$ is not a finite sum of $\ell_p$-spaces, the proof of Theorem~\ref{t:pq} gives nothing, since the number $m$ of pieces is infinite. The following cruder argument gives an exponent $c'$, which improves on Grothendieck's $2$ when $1/p-1/q<1/2$.

\begin{proposition}\label{p:crude}
Let $1\le p\le q\le\infty$, $(p,q)\ne(1,\infty)$, and suppose that
\[
M_1^{-1}\|a\|_q\le\|a\|_E\le M_2\|a\|_p\qquad(a\text{ finitely supported})
\]
(e.g.\ $E$ satisfies an upper $p$-estimate and a lower $q$-estimate). Define $c'\in[1,\infty)$ by
\[
\frac1{c'}=1-\Bigl(\frac1p-\frac1q\Bigr).
\]
Then the nonzero eigenvalues $(\mu_k)$ of every compact integral disjointness preserving $T:X\to X$, counted with algebraic multiplicity, satisfy $\|(\mu_k)\|_{c'}\le M_1M_2\,i(T)$.
\end{proposition}

\begin{proof}
If $p=q$, then $R_A$ is an isometry of $\ell_p^A$, so $\rho(T)\le M_1M_2$, and the claim is Theorem~\ref{t:trace}(a). Let $p<q$, put $1/t=1/p-1/q\in(0,1)$, let $A$ be a finite union of cycles, and choose $h_C>0$ with $\sum_{C\subseteq A}h_C\le1$. Put $\gamma_j=(h_C/|C|)^{1/t}$ for $j\in C$. Factoring
\[
D_\gamma R_A:\ E_A\longrightarrow\ell_q^A\xrightarrow{\ R_A\ }\ell_q^A\xrightarrow{\ D_\gamma\ }\ell_p^A\longrightarrow E_A ,
\]
where $R_A$ is an isometry of $\ell_q^A$ and $\|D_\gamma:\ell_q^A\to\ell_p^A\|=\|\gamma\|_t$ by H\"older's inequality, we get $\|D_\gamma R_A\|\le M_1M_2\|\gamma\|_t\le M_1M_2$, since $\sum_j\gamma_j^t=\sum_Ch_C\le1$. As in the proof of Theorem~\ref{t:pq}, with $\Gamma(C)^{1/|C|}=(h_C/|C|)^{1/t}$,
\[
\sum_{C\subseteq A}|C|^{1-1/t}\,|\mu_C|\,h_C^{1/t}\le M_1M_2\,i(T).
\]
Taking the supremum over $(h_C)$ gives $\bigl(\sum_{C\subseteq A}|C|\,|\mu_C|^{c'}\bigr)^{1/c'}\le M_1M_2\,i(T)$, since $1/c'=1-1/t$. Let $A$ increase.
\end{proof}

Together with Remark~\ref{r:c2}, the eigenvalues lie in $\ell_{\min(c',2)}$. So Proposition~\ref{p:crude} improves on Grothendieck's $\ell_2$ only if $1/p-1/q<1/2$; for instance, $p=1$, $q=4$ gives $c'=4$. Compared with the conjectured exponent $c$, $1/c=1-\frac12(1/p-1/q)$, it loses the factor $\frac12$.

\begin{remark}\label{r:mixed}
Proposition~\ref{p:crude} applies to mixed-norm lattices. Let $G=(\bigoplus_{n}\ell_{p_n})_{\ell_r}$, with $c_0$ in place of $\ell_\infty$, put $p=\min\{r,\inf_np_n\}$ and $q=\max\{r,\sup_np_n\}$, and suppose that $E$ is lattice isomorphic to the closed span of a set of unit vectors of $G$, by an isomorphism $L$ mapping unit vectors to unit vectors. Since $\|a\|_q\le\|a\|_G\le\|a\|_p$, if $(p,q)\ne(1,\infty)$, Proposition~\ref{p:crude} applies with $M_1=\|L\|$, $M_2=\|L^{-1}\|$: the eigenvalues of every compact integral disjointness preserving $T$ lie in $\ell_{c'}$, $1/c'=1-(1/p-1/q)$, with $\|(\mu_k)\|_{c'}\le\|L\|\,\|L^{-1}\|\,i(T)$; this improves on $\ell_2$ when $1/p-1/q<1/2$. If $(p,q)=(1,\infty)$, then $c=2$, and Remark~\ref{r:c2} gives the estimate with an absolute constant. The exponent $c$ of Theorem~\ref{t:pq}, with the same $p$ and $q$, would be optimal whenever $p$ and $q$ are attained, each either by $r$ (if there are infinitely many blocks) or by $p_n$ for an infinite-dimensional block: then $G$ contains a band lattice isomorphic to $\ell_p\oplus\ell_q$, and the optimality part of Theorem~\ref{t:pq} applies. Note that $r$ must be taken into account: for $G=(\bigoplus_n\ell_1)_{c_0}$ we have $c=2$, and by Remark~\ref{r:m} this cannot be improved. Whether $c'$ can be replaced by $c$ is Problem~5 in Section~\ref{s:open}.
\end{remark}

\section{Open problems}\label{s:open}
\begin{enumerate}[leftmargin=*]
\item Does the converse in Theorem~\ref{t:min}(iii) (and hence in Theorem~\ref{t:gen}(c) for $\mathfrak A=\mathfrak I$) hold without condition \textup{(N)}? That is, does every nuclear $W$ as in \eqref{e:W} satisfy $\lambda\in(\D^\times)_a$? By Theorem~\ref{t:min}(iii), a counterexample requires a target $Y$ that is not order continuous and fails the approximation property, and a lattice $E$ such that $E^*$ fails the approximation property; by Remark~\ref{r:N}(c), the ultraproduct condition \textup{(N4)} can fail as well. A natural test case is $Y=\ell_\infty(Z)$ and $E=(\bigoplus_nZ_n)_{\ell_1}$ as in Remark~\ref{r:N}(c).
\item Describe $\D(Y;F,E)$ concretely for natural classes of $Y$. Give an intrinsic criterion, in terms of $(u_j)$ and $Y$, for $\kappa<\infty$ (Remark~\ref{r:kappalit}).
\item Describe $\M_{\mathfrak I_{p'}}(F,E)$ for lattices $E$, $F$ other than
$\ell_p$-spaces (for $\ell_p\to\ell_q$ this is Garling's Theorem~9
\cite{Ga}); the cases of Garling's Theorem~10 left open there are open here
too.
\item For $E=\ell_1$, Theorem~\ref{t:dust} characterizes the $Y$ for which
compact integral disjointness preserving operators are nuclear. For general
$E$ the question is open, except when $Y$ is a separable dual space (or, more
generally, has the Radon--Nikod\'ym property and is complemented in
$Y^{**}$): then every integral operator into $Y$ is nuclear. This covers order
continuous Orlicz spaces and order continuous Lorentz spaces $\Lambda_\phi$
on $(0,\infty)$ with $\phi(t)/t\to\infty$ at $0$ (Corollaries~\ref{c:orlicz}
and~\ref{c:lorentz}). AL-spaces such as $L_1$ are covered by Proposition~\ref{p:AL}. Open: order
continuous $\Lambda_\phi$ with $\phi'(0+)<\infty$, other than $L_1$, and
general $E$.
\item Spectral theory: Theorem~\ref{t:pq} settles the case of finite sums
$E\simeq\ell_{p_1}\oplus\dots\oplus\ell_{p_m}$ sharply; for $K=1$ the constant $m$ is optimal as well (Remark~\ref{r:m}). Let $E$ satisfy an upper $p$-estimate and a lower
$q$-estimate, $1\le p\le q\le\infty$ (e.g.\ $E$ $p$-convex and $q$-concave), and let $1/c=1-\frac12(1/p-1/q)$. Do the eigenvalues of every compact integral disjointness preserving $T$ lie in $\ell_c$, with $\|(\mu_k)\|_c\le C\,i(T)$? By Remark~\ref{r:c2} they always lie in $\ell_2$, so the answer is positive if $p=1$, $q=\infty$; by Proposition~\ref{p:crude} they lie in $\ell_{c'}$, $1/c'=1-(1/p-1/q)$, which is better than $\ell_2$ when $1/p-1/q<1/2$. A natural test case is the mixed-norm lattice $E\simeq(\bigoplus_n\ell_{p_n})_{\ell_r}$ of Remark~\ref{r:mixed}, with infinitely many blocks; it is $p$-convex and $q$-concave with constant $1$ for $p=\min\{r,\inf_np_n\}$, $q=\max\{r,\sup_np_n\}$, and there the exponent $c$ would be optimal. Already $E=(\bigoplus_n\ell_1)_{\ell_2}$, where $c=4/3$ but only the $\ell_2$ bound ($c'=2$) is known, is open. Also: do Theorems~\ref{t:spec} and~\ref{t:trace} extend to non-compact $T$ in the
Riesz or essential-spectrum sense?
\item Characterize the rearrangement invariant spaces with
$\varphi_Y(0+)>0$ that contain a finely divisible $c_0$-sequence (both cases occur, see
the end of Section~\ref{s:ri}).
\end{enumerate}


\end{document}